\documentclass[11pt,a4paper,reqno]{amsart}
\usepackage[T1]{fontenc}
\usepackage[english]{babel}
\usepackage{mathtools,amssymb}
\usepackage{newtxtext,newtxmath}
\usepackage{microtype}
\usepackage[a4paper,textwidth=151mm,textheight=232mm,centering,headheight=14pt,headsep=16pt]{geometry}
\usepackage{enumitem,needspace}
\usepackage{xcolor}
\definecolor{linkink}{HTML}{183C58}
\usepackage[unicode,colorlinks,linkcolor=linkink,citecolor=linkink,urlcolor=linkink,bookmarksnumbered=true]{hyperref}
\usepackage{bookmark}
\hypersetup{pdftitle={Quantitative bilateral asymptotic relations for expansive homeomorphisms},
 pdfauthor={Xiaojun Huang and Zhuang Li},
 pdfsubject={Strong topological Markov property, Hausdorff dimension and convergence rates}}
\newtheorem{theorem}{Theorem}[section]
\newtheorem{lemma}[theorem]{Lemma}
\newtheorem{proposition}[theorem]{Proposition}
\newtheorem{corollary}[theorem]{Corollary}
\newtheorem{named}{Theorem}

\newtheorem*{slowintro}{Theorem~\ref{thm:slow}}
\theoremstyle{definition}
\newtheorem{definition}[theorem]{Definition}
\newtheorem{example}[theorem]{Example}
\newtheorem{question}[theorem]{Question}
\theoremstyle{remark}
\newtheorem{remark}[theorem]{Remark}
\numberwithin{equation}{section}
\newcommand{\Z}{\mathbb Z}
\newcommand{\N}{\mathbb N}
\newcommand{\F}{\mathbb F}

\newcommand{\asym}{\sim_{\mathrm{as}}}
\newcommand{\cl}[1]{[#1]_{\mathrm{as}}}
\newcommand{\A}{\mathcal A}

\newcommand{\Asstar}{\A_2^*}

\newcommand{\hh}{h_{\mathrm{top}}}
\newcommand{\htop}{\hh}
\newcommand{\hd}{\dim_{\mathrm H}}
\newcommand{\dimH}{\hd}
\newcommand{\hdd}[1]{\dim_{\mathrm H,#1}}
\newcommand{\bh}{\overline{\dim}_{\mathrm B}}
\newcommand{\bl}{\underline{\dim}_{\mathrm B}}
\newcommand{\diam}{\operatorname{diam}}
\newcommand{\ind}{\mathbf 1}
\newcommand{\fast}{\mathcal F}

\newcommand{\X}{\Sigma}
\newcommand{\eps}{\varepsilon}
\newcommand{\dd}{\Delta_\alpha}
\newcommand{\dist}{\operatorname{dist}}
\newcommand{\topdim}{\dim_{\mathrm{top}}}
\newcommand{\HH}{\mathcal H}
\newcommand{\norm}[1]{\left\lVert#1\right\rVert_\infty}
\setlist[enumerate]{label=\textup{(\roman*)},leftmargin=2em,itemsep=2pt,topsep=4pt}
\allowdisplaybreaks[1]

\title[Quantitative bilateral asymptotic relations]{Quantitative bilateral asymptotic relations\\
for expansive homeomorphisms}
\author{Xiaojun Huang}
\address{College of Mathematics and Statistics, Chongqing University, Chongqing 401331, China}
\email{hxj@cqu.edu.cn}
\author{Zhuang Li}
\address{College of Mathematics and Statistics, Chongqing University, Chongqing 401331, China}
\email{jiu\_L@qq.com}
\date{}
\subjclass[2020]{Primary 37B05, 37B40. Secondary 37B10, 28A78, 54H20}
\keywords{Bilateral asymptotic pair, strong topological Markov property, Hausdorff dimension, quantitative proximality, expansive homeomorphism}

\begin{document}

\begin{abstract}
Let $T$ be an expansive homeomorphism of an uncountable compact metrizable space $X$ with the strong topological Markov property.
We study the off-diagonal homoclinic relation, consisting of pairs of distinct points whose orbits approach each other in both time directions. Fix $0<\alpha<\infty$ with $\alpha\ge\topdim X$ and $s\in[0,\alpha]$.
We construct a compatible metric $d$ for which $X$ and the relation both have Hausdorff dimension $\alpha$.
For every $\beta>0$, the pairs in this relation satisfying $\liminf_{n\to\infty}n^\beta d(T^nx,T^ny)=0$ form the same set of dimension $s$.
These pairs converge exponentially in both directions. All other distinct homoclinic pairs converge more slowly than every inverse power.
On the binary full shift, for any prescribed sequence $a_n\to\infty$, we can make $a_{|n|}d(\sigma^nx,\sigma^ny)\to\infty$ for every distinct homoclinic pair while keeping the shift $\sigma$ bi-Lipschitz and the fair Bernoulli measure Ahlfors $\alpha$-regular.
For weighted supremum or sum metrics of finite Hausdorff dimension on a full shift, all homoclinic pairs converge faster than every inverse power along one common subsequence.
\end{abstract}
\maketitle

\section{Introduction}

Change one symbol in a two-sided binary sequence. Under iteration of the shift the discrepancy leaves every fixed window in both time directions. In the usual symbolic metric the two orbits approach each other exponentially. How much can this rate change if we prescribe the Hausdorff dimension of the space? Can we also prescribe the dimension of the pairs that approach each other at a given rate?

Let $T$ be a homeomorphism of a compact metrizable space $X$. For a compatible metric $d$, write $x\asym y$ if $d(T^nx,T^ny)\to0$ as $|n|\to\infty$. This is the bilateral asymptotic, or homoclinic, relation. Write $\cl{x}$ for the class of $x$. We study
\begin{align}
 \Asstar(T)&=\{(x,y)\in X^2:x\ne y,\ x\asym y\},\label{eq:offdiag}\\
 \fast_\beta(T,d)&=\{(x,y)\in\Asstar(T):
       \liminf_{n\to\infty}n^\beta d(T^nx,T^ny)=0\},
       \qquad \beta>0.\label{eq:fast}
\end{align}
The lower limit in \eqref{eq:fast} uses positive time. We call the members of $\fast_\beta(T,d)$ \emph{fast pairs} at exponent $\beta$. All product metrics $d_k$ are maximum metrics, and $\hd\varnothing=0$. Uniform continuity in both directions shows that changing the compatible metric preserves \eqref{eq:offdiag}. It can change both the set in \eqref{eq:fast} and the dimension of the relation in \eqref{eq:offdiag}.

Two constructions illustrate the freedom left by a dimension constraint.
Theorem~\ref{thm:main} prescribes the dimension of the fast pairs while keeping the space and the full off-diagonal relation at the same prescribed dimension.
Theorem~\ref{thm:slow} shows that, even on the binary shift, regular ball masses and Lipschitz bounds in both time directions allow all distinct homoclinic pairs to converge arbitrarily slowly.

\subsection{Background and the role of dimension}
Blanchard, Host and Ruette~\cite{BHR} studied forward asymptotic pairs in systems of positive entropy.
For bilateral asymptoticity, Meyerovitch~\cite{Mey} proved an existence theorem for expansive amenable actions with positive entropy and the pseudo-orbit tracing property.
Under the strong topological Markov property (strong TMP), Barbieri, Garc\'ia-Ramos and Li~\cite[Corollary~6.10]{BGL} obtained distinct asymptotic tuples of every finite length for expansive actions of countable amenable groups with positive entropy.

Meng and Huang~\cite[Theorem~1.2]{MH} established the existence of an off-diagonal homoclinic pair for expansive amenable actions with positive entropy and strong TMP on compact Hausdorff spaces, allowing uncountable groups.
On countably infinite compact metric spaces, Artigue, Ferrari and Groisman~\cite{AFG} proved that every expansive homeomorphism has a distinct homoclinic pair, without assuming strong TMP.

For integer actions we ask which points have a distinct homoclinic partner.
The classical countability bound for each homoclinic class of an expansive homeomorphism is due to Williams~\cite{Williams} (see also Morales~\cite[p.~1]{Morales}).
We show that under strong TMP every class is countably infinite apart from finitely many singletons. No entropy assumption is needed.
The key observation is that at each fixed scale the boundary of an integer interval has a neighborhood of bounded cardinality, independently of its length.

Quantitative recurrence suggests a scale for \eqref{eq:fast}. By Boshernitzan's theorem~\cite[Theorem~1.2]{Bos}, if $\HH^a(X)$ is $\sigma$-finite for some $a>0$, then every invariant probability $\mu$ satisfies
\[
 \liminf_{n\to\infty} n^{1/a}d(T^nx,x)<\infty
 \qquad\text{for $\mu$-almost every }x.
\]
The lower limit is zero if $\HH^a(X)=0$. In particular, when $0<\hd(X,d)=\alpha<\infty$, taking $\alpha<a<1/\beta$ gives a zero lower limit at every fixed exponent $0<\beta<1/\alpha$. Boshernitzan and Chaika~\cite{BC} considered quantitative proximality for two moving points. Restriction to homoclinic pairs changes the problem. By countability of the sections, $\Asstar(T)$ has zero $\mu\times\mu$ measure for every nonatomic probability $\mu$ when $T$ is expansive. Its Hausdorff dimension can nevertheless equal that of $X^2$ (Theorem~\ref{thm:cantor-three}).

Fang, Huang, Yi and Zhang~\cite{FHYZ} investigated stable sets, intersections of stable and unstable closures, and scrambled sets. Yuan, Chen and Lin~\cite{YCL} related the dimension of pairs in shifts to densities of approach times. For our pairs the approach times at any fixed tolerance are cofinite. Formula~\eqref{eq:fast} asks how quickly the tolerance may shrink.

\subsection{The size of the relation}
Suppose that $T$ is expansive and has strong TMP (Definition~\ref{def:tmp}). Theorem~\ref{thm:classes} gives a finite invariant set $E$ of periodic points such that
\[
 \#\cl{x}=1\quad(x\in E),\qquad
 \#\cl{x}=\aleph_0\quad(x\notin E).
\]
In particular, every infinite such system has a nontrivial bilateral asymptotic pair. Write $\A_k^*$ for the ordered $k$-tuples of distinct points of a common class and $\pi_1$ for first projection. For every compatible metric $d$, every $B\subseteq X$ and every $k\ge2$ we have
\[
  \hdd{d_k}(\A_k^*\cap\pi_1^{-1}B)\ge\hdd{d}B.
\]
Indeed the projection covers $B\setminus E$. The inequality can be strict, even for $k=2$ and $B=X$.

For each $\lambda>1$ sufficiently close to one we construct a compatible metric $\rho$ in which equality holds simultaneously for all $B$ and $k$. The full relation $\A_k$, allowing repetitions, is a countable union of compact graphs. The first projections on these graphs are bi-Lipschitz with a common bound independent of the graph and of $k$ (Theorem~\ref{thm:graphs}). This uses expansiveness alone. The class dichotomy then allows us to exclude repeated coordinates without losing dimension (Theorem~\ref{thm:dim}). Saturation by asymptotic classes also preserves Hausdorff dimension in this metric. For each nonempty compact invariant set $W$ and each $(x,y)\in\Asstar(T)$, we obtain
\begin{align*}
 \hdd{\rho_k}(\A_k^*\cap\pi_1^{-1}W)
 &=\hd(W,\rho)=\frac{2\hh(T|_W)}{\log\lambda},\\
 \lim_{|n|\to\infty}\frac{-\log\rho(T^nx,T^ny)}{|n|}
 &=\log\lambda .
\end{align*}
Thus the same parameter controls the dimension and the exponential rate. To vary the dimension of the fast pairs independently, we will change how the metric detects discrepancies outside a chosen invariant set.

\subsection{Prescribing the dimension of the fast pairs}
\begin{named}[Simultaneous realization]\label{thm:main}
Let $T$ be an expansive homeomorphism of an uncountable compact metrizable space $X$ with strong TMP. Suppose
\[
 0<\alpha<\infty,\qquad \topdim X\le\alpha,\qquad 0\le s\le\alpha.
\]
There exist a compatible metric $d$ and a closed $T$-invariant set $Y\subseteq X$ such that
\begin{align}
 \hd(X,d)&=\hdd{d_2}\Asstar(T)=\alpha,\label{eq:real-total}\\
 \fast_\beta(T,d)&=\Asstar(T)\cap Y^2,\qquad
 \hdd{d_2}\fast_\beta(T,d)=s\quad(\beta>0).\label{eq:real-fast}
\end{align}
For some $a>0$ all pairs on the right of \eqref{eq:real-fast} satisfy
$d(T^nx,T^ny)=O_{x,y}(e^{-a|n|})$. For every other pair in $\Asstar(T)$,
\[
 \lim_{|n|\to\infty}|n|^\beta d(T^nx,T^ny)=\infty
 \qquad\text{for every }\beta>0.
\]
For $s=0$ one can take $Y=\varnothing$.
\end{named}

The restriction on $\alpha$ is sharp. Countable spaces have Hausdorff dimension zero, and $\topdim X$ is a lower bound for the Hausdorff dimension in every compatible metric~\cite{HW}.
For the space alone, the classical Pontrjagin--Schnirelmann theorem gives a metric attaining this lower bound (see Lindenstrauss and Tsukamoto~\cite[\S5]{LT}).
Theorem~\ref{thm:main} also controls the homoclinic relation and the fast pairs at the endpoint $\alpha=\topdim X>0$.
Once $\alpha$ and $s$ are fixed, neither the metric nor the invariant set depends on $\beta$.

The proof starts with a structural result. Under expansiveness and strong TMP, uncountability of $X$, positive topological entropy and the existence of binary horseshoes of arbitrarily large return time are equivalent (Theorem~\ref{thm:horseshoe}). On the union of the translates of a horseshoe, parity checks of forbidden words select the pairs in $Y^2$. We then extend the metric while keeping it unchanged on this union. The delicate point is to control dimension on a compact graph while detecting a discrepancy over a long time interval. Lemmas~\ref{lem:detector} and~\ref{lem:palette} give bounds independent of the length of that interval.

\subsection{Arbitrarily slow convergence on the binary shift}
Taking $s=0$ and $Y=\varnothing$ in Theorem~\ref{thm:main} rules out every polynomial rate. On the binary shift one may prescribe an arbitrary comparison sequence in advance and still control the mass of every ball. We state the result of Section~\ref{sec:regular} here.

\begin{slowintro}
Let $\Sigma=\mathbb F_2^\Z$ with the shift $\sigma$. For every $\alpha>0$ and every positive sequence $a_n\to\infty$ there is a compatible translation-invariant ultrametric $d$ such that the fair Bernoulli measure is Ahlfors $\alpha$-regular, both $\sigma$ and $\sigma^{-1}$ are $2^{8/\alpha}$-Lipschitz, and
\[
 \hd(\Sigma,d)=\hdd{d_2}\Asstar(\sigma)=\alpha .
\]
For every $(x,y)\in\Asstar(\sigma)$ one has
\[
 \lim_{|n|\to\infty} a_{|n|}\,d(\sigma^nx,\sigma^ny)=+\infty .
\]
\end{slowintro}

The metric depends on $(a_n)$ and works for all pairs at once. Translation invariance refers to addition in $\mathbb F_2^\Z$. The metric records parity on long arithmetic progressions. The number of independent observations at each scale determines the ball masses. The lengths of the progressions determine how long a discrepancy remains detectable.

\subsection{Compact families in a prescribed metric}
We now keep $d$ fixed. Put
\[
 D_n(\boldsymbol{x})=\max_{1\le i<j\le k}d(T^nx_i,T^nx_j)
 \quad\text{for }\boldsymbol{x}=(x_1,\ldots,x_k).
\]
The next theorem gives exact measure estimates inside the full relation even when no polynomial rate is available.

\begin{named}[Compact families of prescribed dimension]\label{thm:fixed}
Let $T$ be an expansive homeomorphism with strong TMP and let $0<\alpha=\hd(X,d)<\infty$. For each $k\ge2$ and $0<s<\alpha$ there is a compact set $K_s\subseteq\A_k^*$ such that
\begin{align}
 0&<\HH^s_{d_k}(K_s)<\infty,\qquad
 \inf_{\boldsymbol{x}\in K_s}\min_{i<j}d(x_i,x_j)>0,\label{eq:exact-s}\\
 &\lim_{|n|\to\infty}\sup_{\boldsymbol{x}\in K_s}D_n(\boldsymbol{x})=0.\label{eq:uniform}
\end{align}
In fact a single sequence $b_n\uparrow\infty$, independent of $k$ and $s$, can be inserted as a factor $b_{|n|}$ in \eqref{eq:uniform}. If $\HH^\alpha_d(X)>0$, the conclusion includes $s=\alpha$.
\end{named}

For $k=2$ this gives a compact set of pairs of dimension exactly $s$, uniformly separated at time zero and uniformly asymptotic on both tails. The following examples show why one cannot in general take $b_n=n^\beta$, even for small $\beta$.

\begin{named}[Three conjugate systems on the Cantor set]\label{thm:cantor-three}
Let $C$ be the middle-thirds Cantor set with Euclidean distance $e$ and put $\alpha_C=\log 2/\log 3$. There are three homeomorphisms $T_1,T_2,T_3$ of $C$, each conjugate to the two-sided binary full shift. They are expansive, topologically mixing, have strong TMP and have entropy $\log 2$. For every $\beta>0$,
\[
\begin{array}{c|ccc}
 & \hd(C,e)&\hdd{e_2}\Asstar(T_i)&\hdd{e_2}\fast_\beta(T_i,e)\\ \hline
 T_1 & \alpha_C &\alpha_C&\alpha_C\\
 T_2 & \alpha_C &\alpha_C&0\\
 T_3 & \alpha_C &2\alpha_C&2\alpha_C
\end{array}
\]
For $T_2$ the fast relation is empty. For $T_1$ and $T_3$ every nontrivial asymptotic pair converges exponentially in both directions.
\end{named}

The first two rows keep even the dimension of the full relation fixed. The third row attains the dimension of $C^2$ with countable sections over every point. We turn to a quantity that bounds the speed in a given system.

\subsection{Rates from finite observations}
Fix an expansivity constant $c$ for $d$. For $m\ge0$ define
\begin{equation}\label{eq:omega}
 \omega_d(m)=\max\{d(u,v):d(T^ju,T^jv)\le c\text{ for all }|j|\le m\}.
\end{equation}
This is the largest initial separation consistent with the observations in a centered window. The next estimate uses only expansiveness.

\begin{named}[Observation windows]\label{thm:window}
For every expansive homeomorphism of a compact metric space, $\omega_d(m)\downarrow0$. If $d(T^jx,T^jy)\le c$ for $|j|>N$, then
\begin{equation}\label{eq:window-mod}
 d(T^nx,T^ny)\le\omega_d(|n|-N-1)\qquad(|n|>N).
\end{equation}
Consequently the following assertions hold.
\begin{enumerate}
\item If $\liminf_m m^\beta\omega_d(m)=0$, then $\fast_\beta(T,d)=\Asstar(T)$.
If $\limsup_m m^{-1}\log(1/\omega_d(m))>0$, this equality holds for every $\beta>0$, with $1/0=\infty$.
\item With
\begin{equation}\label{eq:bn}
 b_n=\bigl(\omega_d(\lfloor n/2\rfloor)+1/n\bigr)^{-1/2}\quad(n\ge1)
\end{equation}
we have $b_n\uparrow\infty$ and $b_{|n|}d(T^nx,T^ny)\to0$ for every asymptotic pair. Convergence is uniform for pairs with a common $N$ in the tail assumption.
\end{enumerate}
\end{named}

Under strong TMP, part~\textup{(i)} gives $\hdd{d_2}\fast_\beta(T,d)\ge\hd(X,d)$ whenever the corresponding condition holds. Part~\textup{(ii)} chooses $b_n$ after the metric is fixed. Theorem~\ref{thm:slow} shows why this dependence is necessary, even for a fixed shift and a fixed Ahlfors exponent.

\subsection{Coordinate weights and further questions}
In a coordinate metric, a large distance between sequences differing on a finite set forces at least one of the corresponding coordinates to carry appreciable weight. If this happens at every large time, small balls must fix many symbols. Finite Hausdorff dimension prevents this.

\begin{named}[Coordinate weights]\label{thm:weights}
Let $\Sigma=\mathcal B^{\Z}$ be the full shift over a finite alphabet with at least two letters. Let $w_j>0$ tend to zero as $|j|\to\infty$ and take either metric
\[
 d_w(x,y)=\sup_{j:x_j\ne y_j}w_j,\qquad
 d_w'(x,y)=\sum_{j:x_j\ne y_j}w_j ,
\]
where $\sup\varnothing=0$ and the sum metric requires $\sum_jw_j<\infty$. Write $d$ for the chosen metric. If $\alpha=\hd(\Sigma,d)<\infty$, then for every $\beta>0$
\begin{equation}\label{eq:weights}
 \fast_\beta(\sigma,d)=\Asstar(\sigma),\qquad
 \hdd{d_2}\fast_\beta(\sigma,d)=\alpha .
\end{equation}
There is a single sequence $n_\ell\uparrow\infty$ along which
$n_\ell^\beta d(\sigma^{\pm n_\ell}x,\sigma^{\pm n_\ell}y)\to0$
for both signs, all $\beta>0$ and all $(x,y)\in\Asstar(\sigma)$.
\end{named}

The weights need not be monotone or decay exponentially. Section~\ref{sec:question} gives a criterion that does not require symbolic coordinates. Suppose $T$ is expansive with strong TMP and $0<\hd(X,d)<\infty$. Lipschitz orbit splicing then gives equality of the dimensions of the relation and the space. If $T$ is also topologically mixing and the translated splicing constants grow subexponentially, every distinct homoclinic pair is fast at every positive exponent (Propositions~\ref{prop:geometric} and~\ref{prop:mixing}).

\subsection{Organization}
Sections~\ref{sec:classes} and~\ref{sec:dim} establish the class and graph theorems. Section~\ref{sec:fixed} proves Theorems~\ref{thm:window}, \ref{thm:fixed} and~\ref{thm:weights}. Sections~\ref{sec:horseshoe}--\ref{sec:extension} prove Theorem~\ref{thm:main}. Sections~\ref{sec:regular} and~\ref{sec:examples} prove Theorems~\ref{thm:slow} and~\ref{thm:cantor-three}, respectively. Section~\ref{sec:question} treats orbit splicing and mixing. Appendix~\ref{sec:entropy} gives the entropy calculation for the separation-time metric.

\section{Asymptotic classes and relations}\label{sec:classes}

Let $T$ be a homeomorphism of a nonempty compact metrizable space $X$ with compatible metric $d$. Write
\[
 d_J(x,y)=\sup_{j\in J}d(T^jx,T^jy)\quad(J\subseteq\Z),\qquad d_\varnothing=0.
\]
Intervals of times are understood to consist of integers. We write $\N=\{1,2,\ldots\}$. All logarithms are natural unless a base is indicated. For a totally bounded metric space, $\bl$ and $\bh$ denote the lower and upper limits of $\log N(r)/\log(1/r)$, where $N(r)$ is the minimum number of radius-$r$ balls in a cover. We use Hausdorff measure defined by countable covers with cost $\sum_i(\diam U_i)^s$ as the allowed diameters tend to zero. We repeatedly use countable stability of Hausdorff dimension and the mass distribution principle. The latter follows by summing a bound $\nu(B(x,r))\le Cr^s$ over balls centered on the set that carries the probability $\nu$.

\begin{definition}\label{def:tmp}
The map $T$ is \emph{expansive} if some $c>0$ satisfies $d_\Z(x,y)\le c\Rightarrow x=y$. It has the \emph{strong topological Markov property} if, for every $\eps>0$, there exist $\delta>0$ and a finite set $S\subset\Z$ containing $0$ with the following property. For every finite $I\subset\Z$, put $J=I+S$. If $d_{J\setminus I}(u,v)\le\delta$, then there is $z\in X$ such that
\begin{equation}\label{eq:splice}
 d_J(z,u)\le\eps,\qquad d_{\Z\setminus I}(z,v)\le\eps .
\end{equation}
\end{definition}

\begin{definition}\label{def:as}
Write $x\asym y$ if $d(T^nx,T^ny)\to0$ as $|n|\to\infty$. Let $\cl{x}$ be the corresponding equivalence class and $\cl{B}=\bigcup_{x\in B}\cl{x}$ the saturation of $B\subset X$. For $k\ge2$ put
\[
\begin{aligned}
 \A_k&=\{(x_1,\ldots,x_k)\in X^k:x_i\asym x_1\ \text{for all }i\},\\
 \A_k^*&=\{\boldsymbol{x}\in\A_k:x_i\ne x_j\ \text{whenever }i\ne j\},\\
 E_k&=\{x\in X:\#\cl{x}<k\}.
\end{aligned}
\]
For any compatible metric $\rho$, write $\rho_k(\boldsymbol{x},\boldsymbol{y})=\max_i\rho(x_i,y_i)$. We use $\hd\varnothing=0$ and denote first-coordinate projection by $\pi_1$.
\end{definition}

Compactness makes the identity between any two compatible metrics uniformly continuous in both directions. Thus the properties in Definition~\ref{def:tmp} and the relations in Definition~\ref{def:as} are independent of the compatible metric.

\begin{theorem}[Class dichotomy]\label{thm:classes}
Suppose that $T$ is expansive and has strong TMP. There is a finite invariant set $E$ of periodic points such that
\begin{equation}\label{eq:classes}
 \#\cl{x}=\begin{cases}1&x\in E,\\ \aleph_0&x\in X\setminus E.\end{cases}
\end{equation}
In particular, $E_k=E$ for every $k\ge2$.
\end{theorem}

Expansiveness alone gives the countability bound~\cite{Williams}. Strong TMP lets us control the exceptional points uniformly in $k$. We first bound $\#E_k$ by counting the possible orbit segments near the two ends of an interval. Periodicity then forces $E_k=E_2$ for every $k$.

\begin{theorem}[Dimension of the relation]\label{thm:dim}
Under the hypotheses of Theorem~\ref{thm:classes}, there is $\lambda_0>1$ such that for each $1<\lambda<\lambda_0$ there is a compatible metric $\rho=\rho_\lambda$ for which $T$ and $T^{-1}$ are $\lambda$-Lipschitz and
\begin{equation}\label{eq:entropy}
 D:=\hd(X,\rho)=\bl(X,\rho)=\bh(X,\rho)=\frac{2\hh(T)}{\log\lambda}.
\end{equation}
For this same metric, every $B\subset X$ and every $k\ge2$ satisfy
\begin{align}
 \hdd{\rho_k}(\A_k^*\cap\pi_1^{-1}B)&=\hdd{\rho}(B\setminus E)=\hdd{\rho}B,\label{eq:local}\\
 \hdd{\rho}\cl{B}&=\hdd{\rho}B.\label{eq:saturation}
\end{align}
If $0\le s<D$, there is a compact $K\subset\A_k^*$ of dimension greater than $s$ such that $\inf_{\boldsymbol{x}\in K}\min_{i<j}\rho(x_i,x_j)>0$.
\end{theorem}

Chen, K\"upper and Xie~\cite[Theorems~1.1 and~1.2]{CKX} construct adapted metrics for which the dimension of the space is $\hh(T)(1/\log a+1/\log b)$. In the common parameter range, setting $a=b=\lambda$ gives the numerical formula in \eqref{eq:entropy}. Appendix~\ref{sec:entropy} verifies that formula directly for the chain metric \eqref{eq:chain} and its restrictions to compact invariant sets. The additional ingredient for \eqref{eq:local} and \eqref{eq:saturation} is the uniform estimate \eqref{eq:graph} on the homoclinic graphs in this same metric.

\begin{theorem}[Compact graphs]\label{thm:graphs}
For an expansive homeomorphism, the metrics in \eqref{eq:entropy} can be chosen so that $\A_k$ is a countable union of compact sets on each of which $\pi_1$ is bi-Lipschitz onto its image. The inverse Lipschitz bound is independent of the set and of $k$. Every class is countable, \eqref{eq:saturation} holds, and
\[
 \hdd{\rho_k}(\A_k\cap\pi_1^{-1}B)=\hdd{\rho}B\qquad(B\subset X).
\]
\end{theorem}

\subsection{A bounded boundary and the class dichotomy}

Fix an expansivity constant $c$. For every $\eta>0$ there exists $L(\eta)\ge1$ such that
\begin{equation}\label{eq:finite-obs}
 d_{[-L(\eta),L(\eta)]}(x,y)\le c\quad\Longrightarrow\quad d(x,y)<\eta .
\end{equation}
Indeed, a sequence of counterexamples with increasing windows has a limit pair at distance at least $\eta$ that stays within $c$ at every time. This contradicts expansiveness. In particular, if a pair stays within $c$ outside a finite interval, it is bilaterally asymptotic. Apply \eqref{eq:finite-obs} after translating the window into either tail.

\begin{proof}[Proof of Theorem~\ref{thm:classes}]
Take $0<\eps<c/4$ and choose $\delta,S$ as in Definition~\ref{def:tmp}. Choose $R\ge1$ with $S\subset[-R,R]$. Cover $X$ by $M$ sets of diameter at most $\delta$ and assign each point one containing set. Put $Q=M^{2R}$.

We first show $\#E_k\le(k-1)Q$. Otherwise take a finite $P\subset E_k$ with more than $(k-1)Q$ elements. For each pair of distinct points in $P$ choose a time at which their distance exceeds $c$. A single interval $I=[-n,n]$ contains all these times. Let $J=I+S$. Since $\#(J\setminus I)\le 2R$, the lists of assigned cover indices of $T^jx$, $j\in J\setminus I$, take at most $Q$ values. There are distinct $u_1,\ldots,u_k\in P$ with the same list.

Apply \eqref{eq:splice} to $u_i,u_1$ to obtain $z_i$ tracing $u_i$ on $J$ and $u_1$ off $I$, within $\eps$. By \eqref{eq:finite-obs}, $z_i\asym u_1$. For $i\ne j$ there is $t\in I$ at which $T^tu_i$ and $T^tu_j$ are more than $c$ apart. Hence $d(T^tz_i,T^tz_j)>c-2\eps>0$. This contradicts $u_1\in E_k$.

Since $T$ carries $\cl{x}$ bijectively onto $\cl{Tx}$, every $E_k$ is invariant. Its finiteness makes every point in it periodic. If $\cl{x}$ is finite, choose $k>\#\cl{x}$. The \emph{entire} class lies in $E_k$. For any $y\in\cl{x}$, let $p$ be a common period of $x$ and $y$. Then
\[
 d(x,y)=d(T^{mp}x,T^{mp}y)\longrightarrow0\qquad(m\to\infty).
\]
Thus every finite class is a singleton. Taking $E=E_2$ gives $\#E\le Q$ and $E_k=E$ for every $k$. Countability follows from Theorem~\ref{thm:graphs}, proved independently below.
\end{proof}

\begin{example}\label{ex:step}
The binary subshift forbidding $10$ consists of the two constant points and the sequences that change once from $0$ to $1$. Each constant point forms a singleton class. All the step sequences belong to one countably infinite class. This subshift of finite type has strong TMP by the argument below, so the exceptional set can be nonempty. Positive entropy and strong TMP are also compatible with a failure of transitivity. For instance, take the union of two full shifts on disjoint alphabets of size at least two, forbidding transitions between the alphabets.
\end{example}

Indeed, suppose membership in a subshift is determined by allowed blocks on translates of $[-r,r]$. For a given $\eps$ choose $m$ such that agreement on $[-m,m]$ implies distance at most $\eps$. Use $S=[-R,R]$ with $R=\max\{m,2r,1\}$ and choose $\delta$ so that distance at most $\delta$ implies agreement on $[-m-2r,m+2r]$. Take $z$ equal to $u$ on $I$ and $v$ elsewhere. Every defining block crossing the boundary contains an outside site in $J\setminus I$, where the assumed agreement covers that block. Hence $z$ is admissible. A window of radius $m$ centered in $I$ meets its exterior only in $J\setminus I$, where $u$ and $v$ agree. A window centered in $J\setminus I$ agrees with both names, and one centered off $J$ misses $I$. This gives \eqref{eq:splice}.

\section{Separation times and dimension}\label{sec:dim}

\subsection{The metric and its scale}

For $x\ne y$ put
\[
 s(x,y)=\min\{|j|:d(T^jx,T^jy)>c\},\qquad s(x,x)=\infty .
\]
Let $L=L(c/2)$ in \eqref{eq:finite-obs}, fix $1<\lambda<2^{1/L}$ and set $q(x,y)=\lambda^{-s(x,y)}$, with $\lambda^{-\infty}=0$. If $t=\min\{s(x,z),s(z,y)\}$ is finite, then for $|j|<t-L$ the two pairs $(T^jx,T^jz)$ and $(T^jz,T^jy)$ satisfy the hypothesis of \eqref{eq:finite-obs} with $\eta=c/2$. It follows that $s(x,y)\ge t-L$. The same bound is immediate when $t\le L$, and $t=\infty$ forces $x=y=z$. Thus
\[
 q(x,y)\le 2\max\{q(x,z),q(z,y)\},\qquad q(T^{\pm1}x,T^{\pm1}y)\le\lambda q(x,y).
\]
The second inequality follows by shifting the time origin. The chain form of Frink's metrization lemma~\cite{Frink} gives a metric
\begin{equation}\label{eq:chain}
 \rho(x,y)=\inf_{x=x_0,\ldots,x_m=y}\ \sum_{j=1}^m q(x_{j-1},x_j),
 \qquad \tfrac14 q\le\rho\le q.
\end{equation}
The infimum is over finite chains in $X$. The comparison and \eqref{eq:finite-obs} give compatibility in one direction, and continuity of every finite family of iterates gives the other. Applying $T$ or $T^{-1}$ to chains gives the asserted Lipschitz bounds.

Here is a short verification of the lower bound in \eqref{eq:chain}. Delete repeated consecutive vertices of a nonconstant chain and let $w_i>0$ be the resulting edge weights, with $W=\sum_i w_i$. Partition $[0,1)$ into successive intervals of lengths $p_i=w_i/W$. In each interval choose the half-open dyadic interval of length $2^{-l_i}$ containing its midpoint, where $l_i=\lceil\log_2(1/p_i)\rceil+1$. The chosen interval lies inside the original one because its length is at most $p_i/2$. The corresponding binary words are prefix-free and in the original order. In their finite prefix tree suppress vertices with one child. Each vertex now represents consecutive edges and each leaf has depth $d_i\le l_i$. Applying the quasi-ultrametric inequality at the division between the two children of each vertex gives
\[
 q(x_0,x_m)\le\max_i 2^{d_i}w_i\le4W .
\]
The same estimate holds for a single edge. Taking the infimum proves the lower bound. The one-edge chain gives the upper bound, and concatenation and reversal give the triangle inequality and symmetry.

We will need a quantitative window estimate in the new metric. With $c_\rho=1/8$, the comparison in \eqref{eq:chain} gives
\begin{equation}\label{eq:obs}
 \rho_{[-m,m]}(u,v)\le c_\rho
 \quad\Longrightarrow\quad \rho(u,v)\le\lambda^{-(m+1)} .
\end{equation}
Indeed, $\rho(T^ju,T^jv)\le1/8$ implies $q(T^ju,T^jv)\le1/2$, hence $d(T^ju,T^jv)\le c$. In particular $c_\rho$ is an expansivity constant for $\rho$.

For related constructions of adapted metrics see Fathi~\cite{Fathi}, Artigue~\cite{Artigue} and Chen, K\"upper and Xie~\cite{CKX}. The comparison in \eqref{eq:chain} remains valid on any compact invariant subsystem, even though a chain joining two of its points may leave the subsystem. This is the comparison used in Appendix~\ref{sec:entropy}.

\subsection{Proof of the graph and dimension theorems}

\begin{proof}[Proof of Theorem~\ref{thm:graphs}]
Fix $0<\eps<c/4$. For each integer $N\ge0$ let
\[
 R_{N,k}=\{\boldsymbol{x}\in X^k:
 d(T^jx_i,T^jx_1)\le\eps\text{ for }|j|>N,\ 2\le i\le k\}.
\]
These sets are compact and $\A_k=\bigcup_{N\ge0}R_{N,k}$ by \eqref{eq:finite-obs}. For each $N$ choose a finite closed cover $\mathcal K_N$ of $X$ by sets of $d_{[-N,N]}$-diameter at most $c/2$. Consider all the compact sets
\begin{equation}\label{eq:charts}
 C=R_{N,k}\cap (X\times K_2\times\cdots\times K_k),
 \qquad K_i\in\mathcal K_N .
\end{equation}
For $\boldsymbol{x},\boldsymbol{y}$ in one such set we claim
\begin{equation}\label{eq:graph}
 \rho(x_1,y_1)\le\rho_k(\boldsymbol{x},\boldsymbol{y})
 \le 4\lambda^L\rho(x_1,y_1).
\end{equation}
First suppose $x_1\ne y_1$ and write $t=s(x_1,y_1)$. If $t\le L$, then $q(x_i,y_i)\le1\le\lambda^Lq(x_1,y_1)$. Otherwise for $|j|<t-L$ we have $d(T^jx_1,T^jy_1)<c/2$ by \eqref{eq:finite-obs}. At such a time with $|j|\le N$, the common set $K_i$ gives $d(T^jx_i,T^jy_i)\le c/2$. For $|j|>N$ the same distance is at most $2\eps+d(T^jx_1,T^jy_1)<c$. Hence $s(x_i,y_i)\ge t-L$, giving the same bound on $q$. Now use \eqref{eq:chain}. If $x_1=y_1$, the two estimates on $[-N,N]$ and its complement hold at every time. Expansiveness gives $x_i=y_i$ for all $i$.

Thus the sets \eqref{eq:charts} are graphs with the asserted uniform bound. For $k=2$, each graph has at most one point over any given $x$, proving countability of $\cl{x}$. Restricting the graphs to $B$ and using countable stability gives dimension at most $\hdd{\rho}B$, while the diagonal gives the reverse inequality. For $k=2$ project these restricted graphs onto the second coordinate. Their images cover $\cl B$, giving \eqref{eq:saturation} since $B\subseteq\cl B$.
\end{proof}

\begin{proof}[Proof of Theorem~\ref{thm:dim}]
The construction above gives the Lipschitz estimates, and Proposition~\ref{prop:entropy} below gives \eqref{eq:entropy} for $W=X$.
The first projection of $\A_k^*\cap\pi_1^{-1}B$ is exactly $B\setminus E$ by Theorem~\ref{thm:classes}. Projection is $1$-Lipschitz, so its image gives the lower bound in \eqref{eq:local}. Theorem~\ref{thm:graphs} gives the upper bound, and a finite set has dimension zero. Finally, the compact sets
\[
 R_{N,k}\cap\{\boldsymbol{x}:\min_{i<j}\rho(x_i,x_j)\ge 1/m\},
 \qquad N\ge0,\quad m\ge1,
\]
cover $\A_k^*$. For $s<D$ at least one has dimension greater than $s$.
\end{proof}

The projection argument also yields, for \emph{every} compatible metric $d$,
\begin{equation}\label{eq:lower}
 \hdd{d_k}(\A_k^*\cap\pi_1^{-1}B)\ge\hdd{d}B
\end{equation}
under the assumptions of Theorem~\ref{thm:classes}. It is natural to ask what remains of this bound if one prescribes a speed of convergence.

\subsection{The rate in the separation-time metric}

\begin{proposition}\label{prop:rate}
For each $(x,y)\in\A_2^*$ the metric \eqref{eq:chain} satisfies
\[
 \lim_{|n|\to\infty}\frac{-\log\rho(T^nx,T^ny)}{|n|}=\log\lambda .
\]
\end{proposition}
\begin{proof}
The set $F=\{j:d(T^jx,T^jy)>c\}$ is finite by asymptoticity and nonempty by expansiveness. Thus $s(T^nx,T^ny)=\min_{j\in F}|n-j|$. This differs from $|n|$ by at most $\max_{j\in F}|j|$. Apply \eqref{eq:chain} and take logarithms.
\end{proof}

In particular, if $D>0$ the rate equals $2\hh(T)/D$. All the sets $\fast_\beta(T,\rho)$ coincide with $\Asstar(T)$. This follows from both sides of \eqref{eq:chain}, including the lower estimate, which rules out a faster exponential rate.

\begin{corollary}\label{cor:localized}
Under the hypotheses of Theorem~\ref{thm:dim}, let $W$ be a nonempty compact invariant subset. Then
\[
 \hdd{\rho_k}(\A_k^*\cap\pi_1^{-1}W)
 =\hdd{\rho}\cl W=\frac{2\hh(T|_W)}{\log\lambda}.
\]
The other coordinates of the tuples may lie anywhere in $X$.
\end{corollary}
\begin{proof}
Apply \eqref{eq:local}, \eqref{eq:saturation} and Proposition~\ref{prop:entropy} to the restriction of $\rho$.
\end{proof}

For instance, sets specified by limits of Birkhoff averages of continuous functions are saturated. If $x\asym y$ and $\varphi\in C(X)$, uniform continuity gives $\varphi(T^jx)-\varphi(T^jy)\to0$ on either tail. The corresponding Ces\`aro averages therefore have the same limits. Formula~\eqref{eq:local} applies to any such set, including the set of generic points of a given invariant measure.

\begin{example}
The full shift on $b$ symbols with the ultrametric $\theta^{-\min\{|j|:x_j\ne y_j\}}$ has dimension $2\log b/\log\theta$ for $\theta>1$, as shown in \eqref{eq:symbolic-dim} below. If this distance is replaced by $\exp(-\min\{|j|:x_j\ne y_j\}^2)$, the $b^{2n+1}$ central cylinders have diameter at most $\exp(-(n+1)^2)$. The space and every finite power then have Hausdorff dimension zero. In both formulas equal points have distance zero.
\end{example}

\section{Quantitative conclusions in a prescribed metric}\label{sec:fixed}

\subsection{A bound from the observation window}
Throughout this section $d$ is the given metric. Fix an expansivity constant $c$ for $d$.

\begin{proof}[Proof of Theorem~\ref{thm:window}]
The constraints in \eqref{eq:omega} define nested nonempty compact sets. Hence the maxima exist and decrease to zero by \eqref{eq:finite-obs}. When $|n|>N$ and $|j|\le |n|-N-1$ we have $|n+j|\ge N+1$. The entire observation window centered at $n$ therefore lies in one tail. Applying \eqref{eq:omega} to the pair $(T^nx,T^ny)$ gives \eqref{eq:window-mod}.

Each asymptotic pair admits such an $N$. For part~\textup{(i)}, take $m$ along a sequence for which $m^\beta\omega_d(m)\to0$ and put $n=m+N+1$. Then
\[
 n^\beta d(T^nx,T^ny)\le
 \left(1+\frac{N+1}{m}\right)^\beta m^\beta\omega_d(m)\longrightarrow0 .
\]
A subsequence on which $\omega_d(m)\le e^{-\gamma m}$ for some $\gamma>0$ works for every power. For part~\textup{(ii)}, the denominator in \eqref{eq:bn} decreases to zero. Once $|n|\ge2N+2$ the bound \eqref{eq:window-mod} gives
\[
 b_{|n|}d(T^nx,T^ny)\le
 \frac{\omega_d(\lfloor|n|/2\rfloor)}
 {\sqrt{\omega_d(\lfloor|n|/2\rfloor)+1/|n|}}
 \le \sqrt{\omega_d(\lfloor|n|/2\rfloor)} .
\]
The final expression is independent of the pair.
\end{proof}

\subsection{Extracting compact families}

\begin{proof}[Proof of Theorem~\ref{thm:fixed}]
Fix $0<\eps<c/4$. Use the compact sets $R_{N,k}$ of Section~\ref{sec:dim}, defined with this $d$ and $\eps$, and put
\[
 K_{N,m}=R_{N,k}\cap
 \{\boldsymbol{x}:\min_{i<j}d(x_i,x_j)\ge 1/m\},
 \qquad N\ge0,\quad m\ge1.
\]
Every tuple of distinct points of a common class belongs to some $K_{N,m}$. Conversely the distances between any two coordinates of a tuple in $K_{N,m}$ are at most $2\eps<c$ at every time $|j|>N$. Theorem~\ref{thm:window}\textup{(ii)} gives
\[
 \lim_{|n|\to\infty} b_{|n|}
 \sup_{\boldsymbol{x}\in K_{N,m}}D_n(\boldsymbol{x})=0
\]
for each nonempty $K_{N,m}$. Thus these compact sets cover precisely $\A_k^*$ and already have both uniformity properties.

By \eqref{eq:lower} with $B=X$ and countable stability, some $K_{N,m}$ has dimension greater than $s$ whenever $0<s<\alpha$. Its $s$-dimensional Hausdorff measure is infinite. Howroyd's compact subset theorem~\cite{How}, applied to this compact metric space, supplies a compact $K_s\subseteq K_{N,m}$ with finite positive $s$-dimensional measure.

At $s=\alpha$, the $1$-Lipschitz projection onto $X\setminus E$ gives
\[
 \HH^\alpha_{d_k}(\A_k^*)\ge\HH^\alpha_d(X\setminus E)=\HH^\alpha_d(X)>0.
\]
Here $\alpha>0$ and $E$ is finite. Countable subadditivity gives a $K_{N,m}$ with positive $\alpha$-dimensional measure. Take that set if its measure is finite, and apply Howroyd's theorem again otherwise.
\end{proof}

\subsection{A common sequence of times for coordinate metrics}

\begin{proof}[Proof of Theorem~\ref{thm:weights}]
Use $(\sigma x)_j=x_{j+1}$. Distinct sequences are bilaterally asymptotic exactly when their disagreement set $F=\{j:x_j\ne y_j\}$ is finite. Indeed an unbounded sequence of disagreements reaches the origin at times unbounded in absolute value. A finite set eventually misses every fixed window on either tail. In both metrics, for every $n\in\Z$,
\begin{equation}\label{eq:weight-comparison}
 \max_{j\in F}w_{j-n}\le d(\sigma^nx,\sigma^ny)
 \le |F|\max_{j\in F}w_{j-n}.
\end{equation}

For each integer $\ell\ge1$ we claim that there are arbitrarily large positive integers $n$ such that
\begin{equation}\label{eq:good-times}
 \max_{\substack{|j|\le\ell\\ \varepsilon=\pm1}}
          w_{j+\varepsilon n}<n^{-\ell}.
\end{equation}
Otherwise, for every large $N$ and each $n\in[N,2N]$, some index $j\pm n$ with $|j|\le\ell$ has weight at least $(2N)^{-\ell}$. An index can serve at most $2(2\ell+1)$ different times. Hence at least $c_\ell N$ distinct indices have weight at least $(2N)^{-\ell}$, where $c_\ell=1/(4\ell+2)$.

Every closed ball of radius $r_N=(2N)^{-\ell}/2$ fixes all these symbols. The uniform Bernoulli probability $\mu$ therefore satisfies
\[
 \mu(B_d(x,r_N))\le |\mathcal B|^{-c_\ell N}
 \qquad(x\in\Sigma).
\]
For any $p>0$ the right side is $o(r_{N+1}^p)$. If $r_{N+1}\le r\le r_N$, monotonicity gives $\mu(B_d(x,r))\le r^p$ for all sufficiently large $N$. The mass distribution principle gives $\hd(\Sigma,d)\ge p$ for every $p>0$, a contradiction. This proves \eqref{eq:good-times}.

Choose $n_\ell>\max\{\ell,n_{\ell-1}\}$ satisfying \eqref{eq:good-times}, starting with $n_0=0$. For any fixed $F$ and $\beta>0$, once $F\subseteq[-\ell,\ell]$ we have
\[
 n_\ell^\beta d(\sigma^{\pm n_\ell}x,\sigma^{\pm n_\ell}y)
 \le |F|n_\ell^{\beta-\ell}\longrightarrow0.
\]
The choice of times precedes the choice of the pair and the exponent.

For the dimension assertion, fix $F$ and both lists of symbols on $F$. The second sequence is obtained from the first by replacing one prescribed list by the other. Two points of this graph have the same disagreement set in their first coordinates as in their second coordinates. The graph is therefore isometric to its first projection. There are countably many such graphs, and their first projections cover $\Sigma$. This proves \eqref{eq:weights}.
\end{proof}

\begin{example}[A slowly shrinking observation window]\label{ex:spikes}
The condition in Theorem~\ref{thm:window}\textup{(i)} is sufficient. To see why it need not hold in Theorem~\ref{thm:weights}, take the binary full shift and the supremum metric with $w_j=2^{-|j|}$ except that
\[
 w_{-2^{k^3}}=2^{-k^2}\qquad(k\ge1).
\]
The dimension is $2$. Indeed the weights dominate the usual ones, giving the lower bound. At scale $2^{-m}$ it suffices to fix $[-m,m]$ and the exceptional sites with $k^2<m$. There are at most $2^{2m+1+\sqrt m}$ resulting cylinders of diameter at most $2^{-m}$, giving the upper bound.

For $c=1/2$ the only weight exceeding $c$ is $w_0$. Thus $\omega_d(m)=\sup_{|j|>m}w_j$. If $2^{(k-1)^3}\le m<2^{k^3}$, this is at least $2^{-k^2}$. Every product $m^\beta\omega_d(m)$ tends to infinity, yet Theorem~\ref{thm:weights} applies. The window estimate takes a maximum over all pairs at each time. A given pair has only finitely many moving discrepancies.
\end{example}

\section{Horseshoes and cardinality}\label{sec:horseshoe}

A binary horseshoe of return time $L$ is a compact set $K\subset X$
such that $T^L K=K$ and $(K,T^L)$ is conjugate to the full two-sided
shift on two symbols. The sets $T^iK$ for $0\le i<L$ may overlap.

\begin{theorem}\label{thm:horseshoe}
Let $T$ be an expansive homeomorphism with the strong topological Markov
property. The following conditions are equivalent.
\begin{enumerate}
\item $X$ is uncountable.
\item $\htop(T)>0$.
\item $T$ has binary horseshoes of arbitrarily large return time.
\end{enumerate}
For each such horseshoe the compact invariant set
$Y=\bigcup_{i=0}^{L-1}T^iK$ has entropy $(\log 2)/L$.
Every point of $Y$ has a distinct bilateral asymptotic partner in $Y$.
\end{theorem}

We first give the construction for positive entropy. We use the
separation estimate~\eqref{eq:obs} in the adapted metric $\rho$.
In this section write $c=c_\rho$ and $C=1$, so the bound there is at most $C\lambda^{-m}$. Thus agreement to within $c$
on a window of radius $m$ implies distance at most $C\lambda^{-m}$
at its center.

\begin{lemma}\label{lem:two-return-segments}
Suppose $\htop(T)>0$. Given $R\ge1$ and $\delta>0$, there are
arbitrarily large $L$ and points $x_0,x_1\in X$ such that
\begin{align}
 \rho_{[-R,R]}(T^Lx_i,x_j)&<\delta/3 &&(i,j\in\{0,1\}),\label{eq:hs-collar}\\
 \rho_{[0,L-1]}(x_0,x_1)&>c. \label{eq:hs-separated}
\end{align}
Each $(T^Lx_i,x_j)$ is recurrent in the product system.
\end{lemma}

\begin{proof}
By the variational principle and ergodic decomposition~\cite{Walters}, there is
an ergodic invariant probability $\mu$ of positive entropy. It is
nonatomic, since an ergodic invariant measure with an atom is supported
on a finite orbit. Choose a Borel set $B$ of positive measure with
$\rho_{[-R,R]}$-diameter less than $\delta/3$. The mean ergodic theorem
gives arbitrarily large $L$ for which $E_L=B\cap T^{-L}B$ has measure
greater than $\mu(B)^2/2$.

For such $L$, put $H_L=\operatorname{supp}(\mu|_{E_L})$. If
$\rho_{[0,L-1]}(u,v)\le c$ for all $u,v\in H_L$, then
$T^{\lfloor(L-1)/2\rfloor}H_L$ has diameter at most
$C\lambda^{-\lfloor(L-1)/2\rfloor}$. This contradicts its mass
of at least $\mu(B)^2/2$ for all sufficiently large $L$. Indeed,
compactness and nonatomicity imply
$\sup_x\mu(B_\rho(x,r))\to0$ as $r\downarrow0$.
Choose disjoint neighborhoods in $H_L$ of two separated points so that
every cross pair satisfies~\eqref{eq:hs-separated}. Their intersections
with $E_L$ have positive measure. Select $x_0,x_1$ independently from
the normalized restrictions of $\mu$ to those intersections. Almost surely
the individual points are recurrent and both cross pairs $(T^Lx_i,x_j)$,
$i\ne j$, are recurrent. The latter assertion follows by absolute
continuity with respect to $\mu\times\mu$ and Poincar\'e recurrence for
$T\times T$. Individual recurrence gives recurrence of $(T^Lx_i,x_i)$.
Membership in $E_L$ gives~\eqref{eq:hs-collar}.
\end{proof}

\begin{lemma}\label{lem:horseshoe-gluing}
If $\htop(T)>0$, then $T$ has binary horseshoes of arbitrarily large
return time.
\end{lemma}

\begin{proof}
Choose $0<\eps<c/10$. For this accuracy take $\delta>0$ and a memory
set $S\subset[-R,R]$ from strong TMP, with $R\ge1$.
Take $L,x_0,x_1$ from Lemma~\ref{lem:two-return-segments} with $L>R+1$,
\[
 C\lambda^{-(L-R)}<\delta/3,\qquad
 \frac{C\lambda^{-L}}{1-\lambda^{-L}}<\eps .
\]
For any finite binary word $i_0\cdots i_m$, we construct a point
$z_m$ tracking the last orbit segment to accuracy $\eps$ for all times
$t\ge mL$. Precisely, the reference point at time $t$ is $T^{t-mL}x_{i_m}$.
Start with $z_0=x_{i_0}$. To append the symbol $j$, put $a=(m+1)L$,
$i=i_m$, and $u=T^{-a}x_j$. For $a-R\le t<a$, the window about $t$
of radius $L-R$ lies in $[mL,\infty)$. Applying~\eqref{eq:obs} to
the estimate for the last segment and then~\eqref{eq:hs-collar} gives
$\rho(T^t z_m,T^tu)<2\delta/3$. The same window argument, with
radius $t-mL$, shows that
\[
 \rho(T^tz_m,T^{t-mL}x_i)\longrightarrow0\quad(t\to\infty).
\]
By recurrence of $(T^Lx_i,x_j)$ there are $q\to\infty$ for which
the pairs $(T^{q+L}x_i,T^q x_j)$ return arbitrarily close to
$(T^Lx_i,x_j)$, also in the finite-window product metric of radius $R$.
For these $q$ sufficiently far along the return sequence we have
$\rho_{[a+q,a+q+R-1]}(z_m,u)<\delta$, by the preceding limit and
\eqref{eq:hs-collar}. The two collar estimates permit the application
of strong TMP on $[a,a+q-1]$, taking $u$ on the inside and $z_m$ on
the outside. Pass to a subsequential limit as $q\to\infty$. The
resulting $z_{m+1}$ tracks $T^{t-a}x_j$ to accuracy $\eps$ at
every $t\ge a$ and tracks $T^tz_m$ to the same accuracy at every
$t<a$. In particular, for $t<a$,
\[
 \rho(T^tz_{m+1},T^tz_m)
 \le \min\{\eps,C\lambda^{-(a-1-t)}\}.
\]

Fix $t$ in a previously inserted block $[bL,(b+1)L-1]$.
Its initial discrepancy is at most $\eps$. The next splice adds at
most $\eps$, and the sum from all subsequent splices is at most
$C\sum_{h\ge1}\lambda^{-hL}<\eps$. Thus every finite concatenation
is tracked throughout all its blocks to accuracy $3\eps$, uniformly
in the number of blocks.

For a bi-infinite binary code take the finite concatenations with
indices $-k,\ldots,k$, translate the tracking points by $T^{kL}$,
and pass to a limit. Denote the resulting point by $p$. It satisfies
\[
 \rho(T^{bL+t}p,T^t x_{i_b})\le3\eps
 \quad(b\in\Z,\ 0\le t<L).
\]
Two points tracking the same code stay within $6\eps<c$ for all time,
so expansiveness gives uniqueness. Distinct codes give distinct
points by~\eqref{eq:hs-separated}. The tracking inequalities define
a closed graph on compact spaces, so the coding map is continuous.
Uniqueness gives equivariance under the shift and $T^L$. The image
of this map is the required horseshoe.
\end{proof}

We next treat zero entropy. The argument applies also to subshifts with wandering points.

\Needspace{8\baselineskip}
\begin{lemma}\label{lem:zero-entropy-countable}
A finite-alphabet two-sided subshift with strong TMP and zero entropy
is countable. Each point is eventually periodic in both directions.
\end{lemma}

\begin{proof}
After higher-block recoding we can use the following replacement rule. Two allowed words of the same length with the same first and last symbols may be substituted for one another in any occurrence.

To see this, choose a tracing accuracy in the original symbolic metric that forces equality of the central symbol. Obtain $S\subset[-R,R]$ and $\delta$ from strong TMP. Take $D$ so that agreement on $[-D,D]$ implies distance at most $\delta$, and use blocks of radius $R+D+1$ as new symbols. Suppose two recoded words on $[0,n]$ have matching endpoints. For $I=[1,n-1]$, each point of $(I+S)\setminus I$ is within $R$ of an endpoint. Agreement of the two endpoint blocks therefore supplies the $\delta$-bound on this collar. The splice has the required original symbols on $I$ and its complement. Matching endpoint blocks ensure that every recoded symbol crossing an endpoint is also correct. If $I$ is empty there is nothing to change.

In the terminology of Chandgotia, Han, Marcus, Meyerovitch and Pavlov~\cite[Propositions~3.4 and~3.5]{CHMMP}, this rule characterizes one-dimensional topological Markov fields, and every such field is sofic. We derive eventual periodicity directly from the rule to make explicit where zero entropy is used.

Consider the right tail of a point. Infinitely many disjoint copies
of a word $Uq$ occur there, where $U$ is nonempty and starts with
the symbol $q$. Indeed, each disjoint window of length one more than
the alphabet size contains two equal symbols, and there are only
finitely many possible intervening words. We claim that the periodic
point $U^\infty$ belongs to the subshift. Gather any prescribed
finite number of the chosen copies next to one another as follows.
Suppose a run of $r$ copies of $U$ is followed by a gap $G$ and
the next copy, giving $U^r G Uq$. If $G$ is nonempty it starts
with $q$. Replace $GUq$ by $UGq$, which already occurs starting
at the last $U$ of the run. The two words have equal length and
endpoints $q$. This extends the run to $r+1$ and preserves the
positions of the remaining chosen copies. An empty gap needs no
replacement. Thus every finite power of $U$ occurs, proving the
claim by compactness.

Select infinitely many of the original starts in one residue class
modulo $|U|$. If the tail is not eventually periodic, then between
two successive selected starts there is a word $W$ distinct from
$V=U^{|W|/|U|}$. Both $Wq$ and $Vq$ are allowed with the same
endpoints. On the periodic point $U^\infty$ independently replace
any finite collection of aligned copies of $Vq$ by $Wq$. Neighboring
blocks share only their unchanged endpoint. Passing to limits yields
every concatenation of $V,W$, giving entropy at least
$(\log 2)/|W|$. Zero entropy excludes this case. Applying the argument
to the reversed language proves eventual periodicity on the left.
There are only countably many choices for the two periodic tails
and the intervening finite word.
\end{proof}

\begin{proof}[Proof of Theorem~\ref{thm:horseshoe}]
If $\htop(T)=0$, the adapted entropy--dimension formula gives
$\dimH(X,\rho)=0$. Hence $X$ has covering dimension zero and admits
a finite clopen partition of mesh less than $c$. Its two-sided itinerary
map is a continuous injection by expansiveness, hence a conjugacy to
a finite-alphabet subshift. Strong TMP passes through this conjugacy
by uniform continuity in both directions. Lemma~\ref{lem:zero-entropy-countable}
makes $X$ countable. Positive entropy implies the horseshoe assertion
by Lemma~\ref{lem:horseshoe-gluing}, and a horseshoe is uncountable.
For the invariant union $Y$, each $T^iK$ has $T^L$-entropy $\log 2$.
The finite-union and iterate formulas for entropy give
$\htop(T|_Y)=(\log 2)/L$. Changing one symbol of a code in $K$
produces a distinct bilateral asymptotic partner for $T^L$. Uniform
continuity of $T^j$ for $0\le j<L$ gives asymptoticity for $T$,
and translating the pair by $T^i$ gives the assertion on each phase.
\end{proof}

\section{Selecting the fast pairs in a symbolic subsystem}\label{sec:symbolic}

We first solve a relative problem. Given a subshift $Z$ and a closed invariant subset $Y$, we want every homoclinic pair in $Y$ to converge rapidly and every other nontrivial homoclinic pair in $Z$ to converge slowly. In this section $\Asstar(\sigma|_Z)$ always refers to pairs in $Z^2$.

Let $Z\subseteq\mathcal B^{\Z}$ be a subshift on $b\ge2$ symbols, with entropy $h>0$. Put
\[
 N(x,y)=\min\{|j|:x_j\ne y_j\},\qquad
 \delta_a(x,y)=e^{-aN(x,y)}\quad (a>0),
\]
where $N(x,x)=\infty$. If $W\subseteq Z$ is a nonempty closed invariant set, then
\begin{equation}\label{eq:symbolic-dim}
 \hd(W,\delta_a)=\bl(W,\delta_a)=\bh(W,\delta_a)
 =\frac{2\hh(\sigma|_W)}{a}.
\end{equation}
Indeed, for the initial metric $2^{-N}$ and threshold $1/2$, separation time is $N$. For small positive $a$ the chain metric in \eqref{eq:chain} is exactly $\delta_a$, since $\delta_a$ is already an ultrametric. Apply the entropy formula of Section~\ref{sec:dim} to $W$. All positive powers of an ultrametric are metrics, and taking the $p$th power divides each of the three dimensions by $p$. This proves \eqref{eq:symbolic-dim} for arbitrary $a$. We also use $\log\#\mathcal L_l(W)=l\hh(\sigma|_W)+o(l)$, where $\mathcal L_l(W)$ denotes its words of length $l$. This follows from the generating cover by the symbols at coordinate zero.

\begin{proposition}[Symbolic selection]\label{prop:selector}
Let $\alpha>0$, $a=2h/\alpha$, and let $Y$ be a closed invariant subset of $Z$, possibly empty. There is a compatible ultrametric $e$ on $Z$ such that
\[
 \hd(Z,e)=\bh(Z,e)=\alpha,\qquad e|_{Y^2}=\delta_a|_{Y^2},
 \qquad \hdd{e_2}\Asstar(\sigma|_Z)\le\alpha .
\]
Every nontrivial homoclinic pair in $Y$ converges at least as fast as $O_{x,y}(e^{-a|n|})$. Every pair $(x,y)\in\Asstar(\sigma|_Z)\setminus Y^2$ satisfies
\begin{equation}\label{eq:slowselect}
 |n|^\beta e(\sigma^n x,\sigma^n y)\longrightarrow\infty
 \quad\text{as }|n|\to\infty,\qquad \beta>0.
\end{equation}
If every point of $Z$ has a nontrivial partner in $Z$, the dimension of the full off-diagonal relation equals $\alpha$.
\end{proposition}

\begin{proof}
Write $\mathcal L(Y)$ for the language of $Y$, with $\mathcal L(\varnothing)=\varnothing$. Put $B=b^2$ and, for $k\ge1$, set
\[
 R_k=2^{B^{2k}},\qquad w_k=2^{-B^k},\qquad
 \mathcal W_k=\left(\bigcup_{l=1}^k\mathcal B^l\right)\setminus\mathcal L(Y).
\]
For $u\in\mathcal W_k$ and $0\le r<k$ use the parity
\[
 P_{k,r,u}(x)=
 \sum_{\substack{|j|\le R_k\\ j\equiv r\pmod k}}
 \ind_{\{x_{[j,j+|u|-1]}=u\}}\pmod 2.
\]
Denote the list of these parities by $P_k(x)$ and use a constant list if $\mathcal W_k$ is empty. Define
\[
 e(x,y)=\max\left\{\delta_a(x,y),\
       \sup_{k\ge1}w_k\ind_{\{P_k(x)\ne P_k(y)\}}\right\}.
\]
Each test is locally constant and only finitely many levels matter at each precision. Together with $e\ge\delta_a$, this proves compatibility. Each term satisfies the strong triangle inequality, so $e$ is an ultrametric.

\emph{Cost of the tests.}
For $e$-diameter at most $2^{-m}$ it suffices to fix the coordinates on $[-l,l]$ for $l=\lceil m\log 2/a\rceil$ and the tests with $B^k\le m$. There are at most
\[
 H_m=\sum_{B^k\le m}k\sum_{i=1}^k b^i=O(\sqrt m\log m)=o(m)
\]
test bits. The number of central words is
$\exp((2l+1)h+o(l))=2^{\alpha m+o(m)}$. Hence $\bh(Z,e)\le\alpha$. The reverse Hausdorff bound follows from \eqref{eq:symbolic-dim} and $e\ge\delta_a$.

For a fixed finite disagreement set and two prescribed symbol lists there, the first central word determines the second. Recording both test lists costs at most $2H_m$ bits. Thus each replacement graph has upper box dimension at most $\alpha$. Countable stability gives the desired Hausdorff upper bound, and the stated equality follows by projecting when partners exist over every point.

\emph{Detection of discrepancies.}
All tests vanish on $Y$. If the discrepancies of two points of $Y$ lie in $[-M,M]$, their distance at time $n$ is at most $e^{aM-a|n|}$. Now take a nontrivial homoclinic pair with $x\notin Y$, interchanging the two points if necessary. Some word of $x$ is forbidden in $Y$. Enlarge its occurrence to include a site of disagreement. The enlarged word $u$ remains forbidden, and
\[
 D_u=\{j:\ind_{\{x_{[j,j+|u|-1]}=u\}}\ne
             \ind_{\{y_{[j,j+|u|-1]}=u\}}\}
\]
is nonempty. It is finite since each relevant block meets a finite disagreement set.

Put $M=\max_{j\in D_u}|j|$ and choose the least $k$ with $R_k\ge|n|+M$.
Eventually $k\ge |u|$ and $k>\diam D_u$. All elements of $D_u-n$ are then inside the window and have distinct residues modulo $k$. At least one parity changes. Thus
\[
 |n|^\beta e(\sigma^n x,\sigma^n y)
 \ge (R_{k-1}-M)^\beta 2^{-B^k}\longrightarrow\infty,
\]
because $\beta B^{2k-2}-B^k\to\infty$. This proves \eqref{eq:slowselect}.
\end{proof}

\begin{lemma}[Choice of the two subsystems]\label{lem:ZY}
Under the hypotheses of Theorem~\ref{thm:main}, there are compact invariant sets $Y\subseteq Z\subseteq X$ and a compatible ultrametric $e$ on $Z$ for which
\begin{align}
 \hd(Z,e)&=\bh(Z,e)=\hdd{e_2}(\Asstar(T)\cap Z^2)=\alpha,\label{eq:subanchor}\\
 \hdd{e_2}(\Asstar(T)\cap Y^2)&=s.\label{eq:subfast}
\end{align}
The two rate assertions of Theorem~\ref{thm:main} hold on $Z$ with $e$ in place of $d$.
\end{lemma}

\begin{proof}
Take a horseshoe $K$ from Theorem~\ref{thm:horseshoe} and put $Z=\bigcup_{i=0}^{L-1}T^iK$.
Each phase is compact and zero-dimensional. The finite closed sum theorem for covering dimension~\cite{HW} gives $\topdim Z=0$. A finite clopen partition of sufficiently small mesh gives a conjugacy of $(Z,T)$ with a finite-alphabet subshift. Its entropy is $h=(\log2)/L$. We work in these symbolic coordinates, distinguishing them from the binary coding of $(K,T^L)$.

For $s=0$ take $Y=\varnothing$. For $s>0$ let $t=s/\alpha$ and set
\[
 u_j=\lfloor(j+1)t\rfloor-\lfloor jt\rfloor\quad(j\in\Z),\qquad
 W_t=\{x\in\{0,1\}^{\Z}: x_j\le z_j\ \forall j
       \text{ for some }z\in\overline{\{\sigma^n u:n\in\Z\}}\}.
\]
This is a compact subshift by projection of a closed subset of a compact product. A block of length $l$ in any template $z$ has $lt+O(1)$ ones by telescoping. There are at most $l+1$ possible template blocks. In fact, they are determined by the consecutive differences of $\lfloor v+it\rfloor$, $0\le i\le l$, as $v$ ranges over $[0,1)$. The right-continuous functions involved have at most $l$ interior breakpoints in total. Orbit closure adds no finite words. Consequently
\[
 2^{lt-1}\le\#\mathcal L_l(W_t)\le(l+1)2^{lt+1}.
\]
The lower estimate uses one fixed template. Thus $\hh(\sigma|_{W_t})=t\log2$. Each point has a partner in $W_t$ obtained by flipping any position at which its template is one.

Transport $W_t$ to $K$ by the binary coding and take the union of its $L$ phases to form $Y$. The finite-union and iterate rules give $\hh(T|_Y)=th$ and every point of $Y$ has a nontrivial partner in $Y$. Apply Proposition~\ref{prop:selector} to $Z,Y$. This proves \eqref{eq:subanchor} and the two rate assertions. On nonempty $Y$, formula~\eqref{eq:symbolic-dim} gives dimension $2th/a=s$. In the metric $\delta_a$ each graph with a prescribed finite replacement is isometric to its first projection. The countable union of these graphs, together with surjectivity of the first projection onto $Y$, proves \eqref{eq:subfast}. For $Y=\varnothing$ the same identity holds by convention.
\end{proof}

\begin{corollary}[Full shift]\label{cor:binary}
For the two-sided binary full shift and arbitrary $\alpha>0$, $0\le s\le\alpha$, one can realize \eqref{eq:real-total} and \eqref{eq:real-fast} by an ultrametric for which both box dimensions of the space also equal $\alpha$.
\end{corollary}
\begin{proof}
Take $K=Z=\{0,1\}^{\Z}$ and $L=1$ in Lemma~\ref{lem:ZY}. The metric given there has upper box dimension $\alpha$, and its Hausdorff dimension gives the matching lower bound.
\end{proof}

\section{Extending the metric to the whole space}\label{sec:extension}

Keep the sets $Y\subseteq Z$ and the metric $e$ from Lemma~\ref{lem:ZY}. Our aim is to preserve $e$ exactly on $Z$ and make all pairs in
\[
 \mathcal D=\Asstar(T)\setminus Z^2
\]
converge slowly. The proof uses two separate estimates. The first bounds the number of real coordinates needed to detect a discrepancy over an arbitrarily long interval. The second bounds the covering numbers after approximating a map on one compact graph. Both bounds are independent of the length of the interval.

\subsection{Finite observations over long intervals}

Fix the adapted metric $\rho$ and use $c=c_\rho$ from \eqref{eq:obs}. Denote by $D_k$ the compact set of pairs $(x,y)$ satisfying
\begin{equation}\label{eq:Dk}
\begin{gathered}
 \rho(x,y)\ge 1/k,\qquad
 \max\{\dist_\rho(x,Z),\dist_\rho(y,Z)\}\ge1/k,\\
 \rho(T^jx,T^jy)\le c\quad\text{for all }|j|>k .
\end{gathered}
\end{equation}
These sets increase to $\mathcal D$ by expansiveness and \eqref{eq:finite-obs} applied to $\rho$. By \eqref{eq:obs} there are constants $B_k$ such that
\begin{equation}\label{eq:tails}
 \rho(T^jx,T^jy)\le B_k\lambda^{-|j|}
 \quad ((x,y)\in D_k,\ j\in\Z).
\end{equation}
Indeed, for $|j|>k$ one may take the window of radius $|j|-k-1$ about $j$. Increase the constant for the remaining times.

\begin{lemma}[Detection on a time interval]\label{lem:detector}
For every $k$ there are an integer $M_k$ and $0<\eta_k\le1$ such that for every positive integer $R$ a continuous map $G_{k,R}:X\to[-1,1]^{M_k}$ can be chosen with $G_{k,R}|_Z=0$ and
\begin{equation}\label{eq:detect}
 \norm{G_{k,R}(T^nx)-G_{k,R}(T^ny)}\ge\eta_k
 \quad ((x,y)\in D_k,\ |n|\le R).
\end{equation}
\end{lemma}

\begin{proof}
If $D_k=\varnothing$, take $M_k=1$, $\eta_k=1$ and $G_{k,R}=0$. Otherwise proceed as follows. Put $u(x)=\dist_\rho(x,Z)$. The functions
$u(x)$ and $u(x)\rho(x,z)$, $z\in X$, are Lipschitz, vanish on $Z$ and distinguish each pair of distinct points not both in $Z$. When the two $u$-values are equal and positive one may take $z=x$. By compactness finitely many, rescaled into $[0,1/8]$, give a vector $f$ with
$\norm{f(x)-f(y)}\ge\delta>0$ on $D_k$. Choose $p$ large enough that
\[
 \sum_{\ell\in\Z\setminus\{0\}}
       \norm{f(T^{\ell p}x)-f(T^{\ell p}y)}<\delta/2
 \quad ((x,y)\in D_k).
\]
This follows from \eqref{eq:tails} and the Lipschitz bound for $f$.

For each $r=0,\ldots,p-1$, form the vector
\[
 U_r(v)=\sum_{\substack{|j|\le R\\ j\equiv r\pmod p}} f(T^jv).
\]
For $|n|\le R$ choose $r\equiv-n\pmod p$. The term $j=-n$ in $U_r(T^nx)-U_r(T^ny)$ contributes $f(x)-f(y)$, and the other terms contribute a vector of norm less than $\delta/2$. A coordinate of the difference has absolute value between $\delta/2$ and $1/8+\delta/2<1/2$. To keep the observations bounded independently of $R$, replace each real coordinate $v$ of every $U_r$ by
\[
 \left(\tfrac12(\cos 2\pi v-1),\ \tfrac12\sin 2\pi v\right).
\]
This vanishes at zero. Two inputs with difference of absolute value in $[\delta/2,1/2]$ have images at sup distance at least $\sin(\pi\delta/2)/\sqrt2$. This gives \eqref{eq:detect} with constants depending only on $k$.
\end{proof}

\subsection{Approximating maps on compact graphs}

Use the Banach space $c_0$ of real sequences tending to zero with the supremum norm. We use two elementary facts. First, a compact ultrametric space embeds isometrically in $c_0$. For our space $(Z,e)$, list the distinct positive distances in decreasing order $r_1>r_2>\cdots$. Only finitely many distances exceed any given positive threshold, as follows by covering with finitely many balls of smaller radius. At level $i$ use as coordinates $r_i$ times the indicators of the finitely many classes of $e(z,z')<r_i$. For a pair at distance $r_i$ the first differing level is $i$. Denote this embedding by $J$.

Second, a continuous $c_0$-valued map on a closed subset of a compact metric space extends continuously with no increase of its supremum norm. Apply the Tietze extension theorem to each real coordinate with its own norm bound. The coordinate bounds tend to zero by compactness of the original image. The extended map is therefore a uniform limit of its finite truncations. In particular, any identically zero coordinate can be kept zero throughout the extension.

We cover $\mathcal D$ by a countable family $\mathcal C$ of compact graphs on which \emph{both} coordinate projections are injective. Indeed, intersect the compact graphs of Theorem~\ref{thm:graphs} for $k=2$ with the transposes of those graphs. Intersect further with products of disjoint closed neighborhoods from a countable collection, for example closures of sufficiently small balls from a countable base. For each projection impose either membership in $Z$ or distance at least $1/m$ from $Z$, $m\ge1$, retaining at least one outside projection. Every nonempty graph $C$ so obtained has disjoint compact projections $P_1,P_2$, each homeomorphic to $C$. If either projection lies in $Z$, then $\topdim C=0$. Otherwise $\topdim C\le q:=\topdim X$.

Write $H^{(2)}(x,y)=(H(x),H(y))$. In the next lemma $N(E,r)$ denotes the smallest number of balls of radius $r$ covering $E$ in the ambient norm.

\begin{lemma}[Uniform covering estimate]\label{lem:palette}
Fix $C\in\mathcal C$, a tolerance $\tau>0$ and a compact set $P\subset c_0$. There are constants $L_\xi=L_\xi(P,\tau,C,J)>0$ for $\xi>0$ with the following property.
For every continuous extension $H:X\to c_0$ of $J$ with $H(X)\subset P$ there is a continuous extension $\widetilde H$ of $J$ with $\|\widetilde H-H\|_\infty<\tau$ such that
\begin{equation}\label{eq:approx-cover}
 N(\widetilde H^{(2)}(C),r)\le L_\xi r^{-\alpha-\xi}
 \qquad(0<r<1,\ \xi>0).
\end{equation}
If a coordinate vanishes on $P$, it may be kept zero throughout the approximation.
\end{lemma}

\begin{proof}
Suppose first that both projections miss $Z$. Cover $P^2$ by open balls of radius $\tau/2$ centered at points of a finite set $V\subseteq P^2$. Pull this cover back under $H^{(2)}|_C$. By the definition of covering dimension, it has a finite open refinement on $C$ of multiplicity at most $q+1$. Take a subordinate partition of unity and label each element by a center of a ball whose preimage contains it. The convex combination of these labels with the partition weights defines a map $\Psi$ within $\tau/2$ of $H^{(2)}|_C$. Each value of $\Psi$ belongs to the convex hull of at most $q+1$ points of $V$.

There are only finitely many such convex hulls, independently of the size of the refinement. Each is a Lipschitz image of a standard simplex of dimension at most $q$ and admits a cover by $O(r^{-q})$ balls. As $q\le\alpha$, this gives \eqref{eq:approx-cover}. The two components of $\Psi$ prescribe consistent values on $P_1$ and $P_2$ by injectivity and disjointness. Extend the difference from $H$ on $P_1\cup P_2$, setting it to zero on $Z$, by coordinatewise extension. Adding the extension to $H$ realizes the required map.

If $P_1\subseteq Z$, keep $J$ there. Approximate $H|_{P_2}$ by a locally constant map with values in a fixed finite $\tau/2$-net in $P$, using a disjoint clopen refinement on the zero-dimensional space $P_2$. Extend the correction by zero on $Z$ as before. The graph image lies in $J(Z)$ times this finite net. Equation~\eqref{eq:subanchor} gives $\bh J(Z)=\alpha$, proving \eqref{eq:approx-cover}. Interchanging the coordinates treats the other case.

In the first case the union of the finitely many convex hulls is fixed before $H$ is chosen. In the second case the same is true of the product of $J(Z)$ with the finite net. Thus one can choose $L_\xi$ uniformly over all $H$ with image in $P$. As the centers belong to $P^2$ or $P$, every coordinate vanishing on $P$ stays zero under convex combinations and under the coordinatewise extension of the correction.
\end{proof}

\Needspace{8\baselineskip}
\subsection{Choice of scales and completion of the proof}

\begin{proof}[Proof of Theorem~\ref{thm:main}]
If $Z=X$, Lemma~\ref{lem:ZY} suffices. Otherwise use a sequence $C_1,C_2,\ldots$ in which each member of $\mathcal C$ occurs infinitely often. If $\mathcal D=\varnothing$, use the empty graph at every step, for which the covering bound is automatic. We now use $k$ for the construction step. Regard $c_0$ as a sequence of disjoint coordinate blocks, the initial one infinite and each subsequent one finite. Extend $J$ to $F_0:X\to c_0$ supported on the initial block. Identify $J$ with its extension by zeros on all later blocks. At each step we allocate finitely many new coordinates. The zero-coordinate assertion in Lemma~\ref{lem:palette} ensures that the approximating map is supported in the blocks already allocated.

Fix $M_k$ and $\eta_k$ from Lemma~\ref{lem:detector} for every $k$ before starting the induction. Set $a_1=1/4$ and $R_0=0$. At step $k$, assume that $F_{k-1}$, $a_k>0$ and $R_{k-1}$ have been chosen. We first obtain a covering bound uniform in the prospective observation length $R$.

\emph{Separation and approximation tolerances.}
Let $\Gamma_k=\{(x,y):\rho(x,y)\ge1/k\}$. The coordinates of $F_{k-1}$ separate the pairs in $\Gamma_k\cap Z^2$. Together with the functions $u$ and $u(\cdot)\rho(\cdot,z)$ from Lemma~\ref{lem:detector} they separate every pair in $\Gamma_k$. Strict separation persists on a neighborhood of each pair. A finite subcover of $\Gamma_k$ selects finitely many additional functions, which vanish on $Z$ and form a vector $Q_k:X\to[-1,1]^{\ell_k}$. Taking the minimum of the continuous separation function over $\Gamma_k$ gives
\[
 \max\big\{\norm{F_{k-1}(x)-F_{k-1}(y)},
       a_k\norm{Q_k(x)-Q_k(y)}\big\}\ge\gamma_k>0
 \qquad ((x,y)\in\Gamma_k).
\]
For an empty constraint choose any positive margin. For each positive integer $R$ set
\[
 H_R=(F_{k-1},a_k Q_k,a_k G_{k,R}),\qquad
 \tau_k=\tfrac1{16}\min\{a_k,\gamma_k,a_k\eta_k\}.
\]
The last two entries occupy block $k$, with all later blocks zero. Every $H_R$ agrees with $J$ on $Z$, and
\begin{equation*}
 H_R(X)\subseteq P_k
 := F_{k-1}(X)\times[-a_k,a_k]^{\ell_k+M_k}\times\{0\}
 \ \subset c_0 .
\end{equation*}
Here $F_{k-1}(X)$ is viewed in blocks $0,\ldots,k-1$. The compact set $P_k$ is independent of $R$ because Lemma~\ref{lem:detector} fixes both the number $M_k$ of coordinates and the bound on their values.

\emph{A covering scale and the next weight.}
Apply Lemma~\ref{lem:palette} with $C_k$, $P_k$ and $\tau_k$. For $\xi_k=1/(2k)$ let $L_k$ denote the resulting constant, common to all $H_R$. Choose $0<r_k<2^{-k}$ so that
\[
 L_k r_k^{-\alpha-\xi_k}(4r_k)^{\alpha+1/k}<2^{-k}.
\]
The left side equals $4^{\alpha+1/k} L_k r_k^{1/(2k)}$ and hence tends to zero as $r_k\downarrow0$. Next choose
$0<a_{k+1}<\min\{a_k/4,r_k/4,\tau_k/4\}$.
Both $a_{k+1}$ and $\eta_{k+1}$ are now fixed, so we can take an integer $R_k>R_{k-1}$ large enough that
\begin{equation}\label{eq:long-scale}
 R_k^{1/k}a_{k+1}\eta_{k+1}\ge k .
\end{equation}
Take $F_k$ to be the approximation to $H_{R_k}$ furnished by Lemma~\ref{lem:palette}. It agrees with $J$ on $Z$, is supported in blocks $0,\ldots,k$ and satisfies
\[
 \|F_k-H_{R_k}\|_\infty<\tau_k,\qquad
 N(F_k^{(2)}(C_k),r_k)\le L_k r_k^{-\alpha-\xi_k}.
\]
The approximation may change earlier coordinates away from $Z$. This freedom is needed for the joint approximation on $C_k$.

\emph{Passage to the limit.}
The new block has norm at most $a_k$. Thus $\|F_k-F_{k-1}\|_\infty\le a_k+\tau_k\le2a_k$. The maps converge uniformly to a continuous extension $F$ of $J$, with
\[
 \|F-F_k\|_\infty\le 2\sum_{j>k}a_j\le\tfrac83 a_{k+1}<\min\{r_k,\tau_k\}.
\]
Consequently $\|F-H_{R_k}\|_\infty<2\tau_k$. Each pairwise distance changes by less than $4\tau_k\le\frac14\min\{\gamma_k,a_k\eta_k\}$. The separation bound on $\Gamma_k$ and the detection estimate \eqref{eq:detect} now yield
\begin{align}
 \norm{F(x)-F(y)}&\ge\gamma_k/2 &&((x,y)\in\Gamma_k),\label{eq:sep-final}\\
 \norm{F(T^nx)-F(T^ny)}&\ge a_k\eta_k/2
           &&((x,y)\in D_k,\ |n|\le R_k).\label{eq:slow-final}
\end{align}
The first inequality implies injectivity. Compactness now makes $d(x,y)=\norm{F(x)-F(y)}$ a compatible metric, and $d|_{Z^2}=e$.

Fix a graph $C$ in the countable cover and restrict to the infinitely many steps for which $C_k=C$. Since $\|F-F_k\|_\infty<r_k$, the same centers yield a cover of $F^{(2)}(C)$ by balls of radius $2r_k$. Its total $(\alpha+1/k)$-cost is at most
\[
 L_k r_k^{-\alpha-\xi_k}(4r_k)^{\alpha+1/k}<2^{-k}.
\]
For every fixed $v>\alpha$, eventually $\alpha+1/k<v$ and $4r_k<1$, so the $v$-cost tends to zero as well. Countable stability gives $\hdd{d_2}\mathcal D\le\alpha$. Equation~\eqref{eq:subanchor} gives $\hdd{d_2}\Asstar(T)=\alpha$. The inequalities
\[
 \alpha=\hd(Z,e)\le\hd(X,d)\le\hdd{d_2}\Asstar(T)
\]
follow from restriction and \eqref{eq:lower}, respectively.

Finally fix $(x,y)\in\mathcal D$ and $\beta>0$. For $R_{k-1}<|n|\le R_k$ and large $k$ we have $(x,y)\in D_k$ and $\beta\ge1/(k-1)$. By \eqref{eq:slow-final} and \eqref{eq:long-scale},
\[
 |n|^\beta d(T^nx,T^ny)
 \ge\tfrac12 R_{k-1}^{1/(k-1)}a_k\eta_k\ge(k-1)/2 .
\]
On $Z$ the metric is $e$, so Lemma~\ref{lem:ZY} completes the proof.
\end{proof}

\section{Slow convergence with a regular invariant measure}\label{sec:regular}
Return to $\X=\{0,1\}^{\Z}$ and let $\dd(x,y)=2^{-2N(x,y)/\alpha}$. Write $\tau_F$ for addition modulo two of the indicator of a finite nonempty set $F\subset\Z$, and $G_F$ for its graph. These graphs cover $\Asstar(\sigma)$.

The long observation windows in Proposition~\ref{prop:selector} raise a further question. Could uniform control of the mass of small balls, together with Lipschitz bounds on the dynamics, force a rate of approach? We formulate the question using the usual invariant probability on the full shift.

\subsection{Ball masses and the measure of maximal entropy}

A Borel probability $\mu$ on $(X,d)$ is \emph{Ahlfors $\alpha$-regular} if there is a constant $C\ge1$ such that
\begin{equation}\label{eq:reg}
 C^{-1}r^\alpha\le \mu(B_d(x,r))\le C r^\alpha
 \qquad (x\in X,\ 0<r\le\diam X).
\end{equation}
Here balls are closed. Both estimates use the same exponent and constants at every center and scale. The upper bound gives $\mathcal H^\alpha_d(X)>0$ by the mass distribution principle. The lower bound applied to disjoint balls of radius $r/3$ around a maximal $r$-separated set gives a cover by $O(r^{-\alpha})$ balls of radius $r$. Hence $\mathcal H^\alpha_d(X)<\infty$ and $\hd(X,d)=\alpha$.

For example, let $\mu=(\tfrac12,\tfrac12)^\Z$ be the fair Bernoulli measure on $\X$. This is the measure of maximal entropy for the binary full shift. In the metric $\dd$, fixing a centered block of $2n+1$ symbols gives mass $2^{-(2n+1)}$ at radius $2^{-2(n+1)/\alpha}$. Successive radii have constant ratio, so \eqref{eq:reg} follows. More generally, the geometry of measures of maximal entropy on shifts of finite type and Smale spaces is studied by Gerontogiannis~\cite{Ger}. We keep the same full shift and the same Bernoulli measure while changing which finite observations determine a ball.

\begin{theorem}[Arbitrarily slow convergence]\label{thm:slow}
Let $\alpha>0$ and let $(a_n)_{n\ge1}$ be any positive sequence tending to infinity. There is a compatible, translation-invariant ultrametric $d$ on $\X=\mathbb F_2^\Z$ for which the following hold.
\begin{enumerate}
\item The fair Bernoulli measure is Ahlfors $\alpha$-regular. Both $\sigma$ and $\sigma^{-1}$ have Lipschitz constant at most $2^{8/\alpha}$.
\item $\hd(\X,d)=\hdd{d_2}\A_2^*=\alpha$.
\item For every $(x,y)\in\A_2^*$,
\begin{equation}\label{eq:slow}
 \lim_{|n|\to\infty}a_{|n|}\,d(\sigma^nx,\sigma^ny)=+\infty .
\end{equation}
\end{enumerate}
\end{theorem}

The metric depends on the prescribed sequence. Theorem~\ref{thm:window}\textup{(ii)} explains the order of the quantifiers. For example, the choice $a_n=\log(n+1)$ gives $\fast_\beta(\sigma,d)=\varnothing$ for all $\beta>0$. In the standard metric $\dd$, the same measure satisfies \eqref{eq:reg} and all the sets in \eqref{eq:fast} equal $\A_2^*$.

\Needspace{6\baselineskip}
\subsection{Proof of Theorem~\ref{thm:slow}}

\emph{A nested family of observations.}
Set $b_1=2$. Having chosen $b_k$, take an integer $b_{k+1}\ge2b_k$ so large that
\begin{equation}\label{eq:choice}
 \inf_{n\ge b_{k+1}/2}a_n
 \ \ge\ k\,2^{8(b_k+k)/\alpha}.
\end{equation}
This uses only $a_n\to\infty$. Define a continuous linear functional over $\F_2$ by
\[
 p_k(x)=\sum_{\substack{|j|\le b_{k+2}\\ k\mid j}}x_j\pmod2 .
\]
For $m\ge1$ let $V_m$ be the linear span over $\F_2$ of the two families
\begin{equation}\label{eq:filtration}
 \{x\mapsto x_j:|j|\le2m\},
 \qquad \{p_k\circ\sigma^i:b_k+|i|\le m,\ i\in\Z\}.
\end{equation}
Write $V_0=\{0\}$ and $r_m=\dim_{\F_2}V_m$. These spaces are increasing, contain every coordinate functional eventually, and satisfy
\begin{equation}\label{eq:translate}
 \{v\circ\sigma^{\pm1}:v\in V_m\}\subseteq V_{m+1}.
\end{equation}
Including translates gradually in \eqref{eq:filtration} gives \eqref{eq:translate}. We next show that this costs only a bounded number of new independent observations at each step.

\emph{Control of the rank.}
For all $m\ge1$,
\begin{equation}\label{eq:rank}
 4m+1\le r_m\le8m,\qquad 0\le r_m-r_{m-1}\le8.
\end{equation}
Indeed, $r_1=5$. For $m\ge2$ the central window adds four coordinates. Whenever $b_{k+2}\le m$, every translate of $p_k$ included at level $m$ has support in $[-2m,2m]$, since $b_{k+2}+|i|\le2m$. Such a functional is already in the span of the central coordinates. Only indices with $b_k\le m<b_{k+2}$ can contribute further. There are at most two such indices, and for each one at most two translates enter at this step. This proves the increment bound. Independence of the $4m+1$ central coordinates gives the lower bound.

\emph{The metric and the ball estimates.}
For $x\ne y$, let
\[
 \ell(x,y)=\min\{m\ge1:v(x)\ne v(y)\text{ for some }v\in V_m\},
 \qquad d(x,y)=2^{-r_{\ell(x,y)}/\alpha}.
\]
Set $d(x,x)=0$ and $\ell(x,x)=\infty$. Agreement on $V_m$ is an equivalence relation. The nested spaces therefore give the ultrametric inequality, and linearity gives invariance under addition by any fixed element of $\X$. Each level uses finitely many coordinates and the levels exhaust the coordinate functionals, so $d$ is compatible.

The condition $\ell(x,y)>m$ prescribes $r_m$ independent binary linear observations of $y$. The corresponding map from a finite coordinate cube onto $\F_2^{r_m}$ is surjective, and every fiber has the same size. Consequently
\begin{equation}\label{eq:mass}
 \mu\{y:\ell(x,y)>m\}=2^{-r_m}.
\end{equation}
Given $0<r\le\diam\X$, let $p$ be the least positive integer such that $2^{-r_p/\alpha}\le r$. Then $B_d(x,r)=\{y:\ell(x,y)>p-1\}$. By \eqref{eq:rank} and \eqref{eq:mass},
\[
 r^\alpha\le 2^{-r_{p-1}}=\mu(B_d(x,r))\le2^8 r^\alpha .
\]
This proves \eqref{eq:reg}, including radii at which a new level first enters the ball.

If $\ell(x,y)=m$, then \eqref{eq:translate} gives $\ell(\sigma^{\pm1}x,\sigma^{\pm1}y)\ge m-1$. The rank bound gives
\[
 d(\sigma^{\pm1}x,\sigma^{\pm1}y)
 \le 2^{-r_{m-1}/\alpha}\le2^{8/\alpha}d(x,y).
\]
Finally, every $\tau_F$ is translation by a fixed finite-support vector. Hence the graphs $G_F$ are isometric copies of $(\X,d)$ in the maximum product metric. Their countable union gives part~\textup{(ii)}.

\emph{Detection at every sufficiently large time.}
Let $F=\{j:x_j\ne y_j\}$ be finite and nonempty, fix $j_0\in F$ and set $M=\max_{j\in F}|j|$. For each large $|n|$ choose the smallest $k\ge1$ with $b_{k+2}\ge2|n|$. Then $k\to\infty$ and
\[
 |n|>b_{k+1}/2\ge b_k .
\]
Eventually $k>\diam F$ and $M+k\le |n|$, since $b_k\ge2^k$. Choose $0\le i<k$ with $i\equiv j_0-n\pmod k$. The discrepancies of $\sigma^{n+i}x$ and $\sigma^{n+i}y$ occur at the sites $F-n-i$. All lie in $[-b_{k+2},b_{k+2}]$ since $M+|n|+i\le2|n|$. Exactly one of these sites is divisible by $k$. Thus $p_k\circ\sigma^i$ distinguishes $\sigma^nx$ from $\sigma^ny$ at a level at most $b_k+k$. Equations~\eqref{eq:choice} and \eqref{eq:rank} now give
\[
 a_{|n|}\,d(\sigma^nx,\sigma^ny)
 \ \ge\ a_{|n|}\,2^{-8(b_k+k)/\alpha}\ \ge\ k .
\]
This proves \eqref{eq:slow} in both time directions.\hfill$\square$

\begin{remark}
For the metric of Theorem~\ref{thm:slow} with $a_n=\log(n+1)$, we have $0<\mathcal H^\alpha_d(\X)<\infty$. Boshernitzan's theorem~\cite[Theorem~1.2]{Bos} gives $\liminf_{n\to\infty}n^{1/\alpha}d(\sigma^nx,x)<\infty$ for $\mu$-almost every $x$. Yet for every $x$ and every $y\in\cl{x}\setminus\{x\}$, the distances $d(\sigma^nx,\sigma^ny)$ decay more slowly than every positive power of $1/n$. This distinction holds for the same invariant probability, metric and transformation.
\end{remark}

\section{Conjugate systems on a fixed Cantor set}\label{sec:examples}

We prove Theorem~\ref{thm:cantor-three} by giving three codings of the same full shift. The prefix length will determine the Euclidean distance up to a constant factor.

\begin{proof}[Proof of Theorem~\ref{thm:cantor-three}]
The binary full shift is expansive and has strong TMP by the argument following Example~\ref{ex:step}. It is mixing since two finite words can be placed independently once their supports are disjoint, and its $2^n$ words of length $n$ give entropy $\log 2$. All four properties pass to each conjugate system. We compute the dimensions and rates separately.

Write \(X=\F_2^{\Z}\) and \((\sigma x)_j=x_{j+1}\). On
\(\{0,1\}^{\N}\), indexed from \(1\), let \(L(u,v)\) be the length of
the common prefix, with \(L(u,u)=\infty\). The digit map
\[
 \kappa(u)=\sum_{j=1}^\infty 2u_j3^{-j}
\]
maps this space bijectively onto \(C\). The first differing digit and
the sum of the remaining tail give
\begin{equation}\label{eq:examples-cantor-distance}
 3^{-(L(u,v)+1)}
 \ \le\ |\kappa(u)-\kappa(v)|\ \le\ 3^{-L(u,v)} .
\end{equation}
Thus we can calculate both dimensions and rates in the prefix ultrametric
\(3^{-L}\). The fair Bernoulli measure gives mass \(2^{-m}\) to a prefix
cylinder of length \(m\). This proves \(\dimH C=\alpha_C\) by the cylinder
cover and the mass distribution principle. Pairs of such cylinders also
give \(\dimH C^2\le 2\alpha_C\).

Each coding \(H\colon X\to C\) below gives the conjugate map
\(H\sigma H^{-1}\). In \(X\) two points are bilaterally asymptotic
exactly when their set of discrepancies is finite. This characterization
is unchanged by any homeomorphism between compact metric spaces, since
such a homeomorphism and its inverse are uniformly continuous. In
particular, writing \(1_F\) for the indicator of a finite set
\(F\subset\Z\), the relation on \(X\) is the countable union of the graphs
\[
 G_F=\{(x,x+1_F):x\in X\},\qquad 0<|F|<\infty .
\]

\emph{The first coding.}
Read the coordinates in the order \(0,1,-1,2,-2,\ldots\), then apply
\(\kappa\). Each translation by \(1_F\) preserves the pulled-back prefix
metric, so each \(G_F\) is an isometric copy of \(X\) in the maximum
product of this metric. Countable stability gives dimension \(\alpha_C\)
for their union. If \(M=\max_{j\in F}|j|\), the discrepancies at time
\(n\) lie outside \([-m,m]\) whenever \(m<|n|-M\). The first \(m\)
digits are read inside this interval. Equation~\eqref{eq:examples-cantor-distance}
therefore gives exponential convergence in both time directions.

\emph{The second coding.}
Begin with the linear observation \(x_0\) over \(\F_2\). At stage \(k\)
append the two coordinates \(x_{-k},x_k\) and the \(k\) parities
\[
 P_{k,r}(x)=\sum_{\substack{|j|\le R_k\\j\equiv r\pmod k}}x_j
 \quad\text{in }\F_2,\qquad 0\le r<k,\qquad R_k=2^{k^3}.
\]
Within each stage, scan the observations in the indicated order, taking
the residues in increasing order. Retain an observation exactly when it
is linearly independent of its retained predecessors. The number \(s_k\)
of digits retained through stage \(k\) is the rank of all observations
through that stage. Independence of the central coordinates and the
total number of observations give
\[
 2k+1\le s_k\le 1+2k+\frac{k(k+1)}2 .
\]
The retained digits define a homeomorphism \(J\) onto \(\{0,1\}^{\N}\).
All finite prefixes are surjective because independent linear forms on
a finite coordinate cube have full rank, so the compact image is the
whole sequence space. The digits depend continuously on \(x\) and
determine every coordinate. Take \(H=\kappa\circ J\). Linearity makes
the pulled-back prefix ultrametric translation invariant. The same
isometric-graph argument as in the first coding gives dimension
\(\alpha_C\) for the complete off-diagonal relation.

Fix a finite discrepancy set \(F\ne\varnothing\), put
\(M=\max_{j\in F}|j|\), and choose the least \(k\) with
\(R_k\ge |n|+M\). For sufficiently large \(|n|\) we have
\(k>\max F-\min F\), so the shifted discrepancies \(F-n\) are contained
in the observation window and occupy distinct residue classes modulo
\(k\). Some \(P_{k,r}\) distinguishes the two iterates. Its value is
determined by the first \(s_k\) retained digits. By
\eqref{eq:examples-cantor-distance} the Euclidean distance is therefore
at least \(3^{-s_k}\). Since \(|n|>2^{(k-1)^3}-M\) eventually, it follows
for every \(\beta>0\) that
\[
 |n|^\beta e(H\sigma^n x,H\sigma^n(x+1_F))
 \ \ge\ (2^{(k-1)^3}-M)^\beta\,3^{-1-2k-k(k+1)/2}
 \ \longrightarrow\ +\infty .
\]

\emph{The third coding.}
Take \(x_0\) as the first digit. On the branch \(x_0=0\), fill the
subsequent positions \(m=1,2,\ldots\) by reading the coordinates
\(-1,-2,\ldots\) at the square positions and the coordinates \(1,2,\ldots\)
at the remaining positions. On the branch \(x_0=1\), reverse the signs
in these two lists. Each branch uses every nonzero coordinate exactly
once, so the digit assignment is a homeomorphism. Apply \(\kappa\) to
the resulting sequence. The first \(m\) positions after the branch digit
use only coordinates in \([-m,m]\). For each finite discrepancy set \(F\),
the iterates therefore have the same branch digit and the same next \(m\)
digits whenever \(0\le m<|n|-\max_{j\in F}|j|\). This proves exponential
convergence of all pairs in \(\Asstar(T_3)\).

Consider the part of \(G_{\{0\}}\) parametrized by \(x_0=0\) and equip
its parameter space with the fair product measure on the nonzero
coordinates. Specifying the first \(m+1\) digits of both graph coordinates
fixes, in each sign, precisely the first
\(\max\{\lfloor\sqrt m\rfloor,m-\lfloor\sqrt m\rfloor\}\) coordinates.
Indeed the two branches interchange the square and nonsquare positions.
For \(m\ge4\) each nonempty product cylinder thus has mass
\[
 2^{-2(m-\lfloor\sqrt m\rfloor)} .
\]
Such cylinders are the closed balls of radius \(3^{-(m+1)}\) in the maximum
prefix metric. For each \(t<2\alpha_C\) with \(t>0\), their masses are
bounded by a constant times \(3^{-t(m+1)}\), since
\(2(m-\lfloor\sqrt m\rfloor)/(m+1)\to2\). The bounded ratio of successive
radii extends the estimate to every radius. The mass distribution principle
gives dimension at least \(2\alpha_C\) for this part of the graph.
The ambient bound for \(C^2\) proves the last row.
\end{proof}

\section{Orbit splicing and rates of convergence}\label{sec:question}

\subsection{Beyond coordinate weights}
For $0<\hd(X,d)=\alpha<\infty$, Boshernitzan's recurrence theorem gives every exponent $0<\beta<1/\alpha$ for almost every point of an invariant probability. Theorem~\ref{thm:weights} gives every $\beta>0$ for every homoclinic pair under the coordinate hypothesis. Its proof uses two properties. Symbols can be chosen independently at many sites, and a large weight forces every small ball to distinguish the corresponding choices. Theorem~\ref{thm:slow} shows that regular ball masses, a bi-Lipschitz transformation and isometric finite flips can coexist with failure of every positive exponent.

\begin{question}\label{q:geometry}
Let $T$ be expansive with strong TMP on a compact metric space $(X,d)$ of dimension $0<\alpha=\hd(X,d)<\infty$. Which geometric conditions on the given metric and the orbit segments of $T$ imply
\begin{equation}\label{eq:Etarget}
 \fast_\beta(T,d)=\Asstar(T),\qquad
 \hdd{d_2}\Asstar(T)=\alpha
 \qquad\text{for every }\beta>0?
\end{equation}
When can one also choose a common sequence of times as in Theorem~\ref{thm:weights}?
\end{question}

We give a sufficient condition for \eqref{eq:Etarget} that makes no reference to a symbolic presentation. Fix an expansivity constant $c$ and choose $0<\eps<c/4$. Take $\delta$ and $S$ from Definition~\ref{def:tmp}. For a finite integer interval $I$, set $J=I+S$ and
\[
 \mathcal U_I=\{(u,v):d_{J\setminus I}(u,v)\le\delta\}.
\]
For $(u,v)\in\mathcal U_I$ write $P_I(u,v)$ for the point tracing $u$ on $J$ and $v$ off $I$ as in \eqref{eq:splice}. It is unique, since any two choices stay within $2\eps<c$ at all times. We ask that $P_I$ be Lipschitz for the maximum metric on its domain. Set $L_I=\max\{1,\operatorname{Lip}(P_I)\}$.

We use the following form of specification. For each $\eta>0$ there is an integer $g\ge1$ such that, for any finite family of finite intervals $I_i$ at pairwise distance at least $g$ and any $u_i\in X$, some $z\in X$ satisfies $d_{I_i}(z,u_i)<\eta$ for all $i$. No periodic tracing point is required.

\begin{proposition}\label{prop:geometric}
Under the assumptions of Question~\ref{q:geometry}, suppose that the maps $P_I$ are Lipschitz for a choice of $\eps,\delta,S$ as above. Then $\hdd{d_2}\Asstar(T)=\alpha$. If $T$ also has specification and, for each fixed finite interval $I$,
\begin{equation}\label{eq:splice-growth}
 \lim_{t\to+\infty}\frac{\log L_{I-t}}{t}=0,
\end{equation}
then \eqref{eq:Etarget} holds.
\end{proposition}

\begin{proof}
\emph{Graphs in the given metric.}
Take $0<\eta<\min\{\eps,\delta/3\}$. For each $I=[-m,m]$ take a finite $\eta$-net $V_I$ in the metric $d_J$. Given $(x,y)\in\Asstar(T)$, choose $m$ large enough that $d_{\Z\setminus I}(x,y)\le\eta$. Choose $v\in V_I$ with $d_J(v,y)\le\eta$. Then $(v,x)\in\mathcal U_I$ and $P_I(v,x)=y$. Indeed the orbit of this splice stays within $\eps+\eta<c$ of that of $y$ on $I$ and off $I$. Thus $\Asstar(T)$ is covered by countably many graphs of the Lipschitz maps $x\mapsto P_I(v,x)$ on their respective domains. The upper dimension bound follows, and \eqref{eq:lower} gives the reverse bound.

\emph{Recovering a local choice.}
Fix $(x,y)\in\Asstar(T)$. Enlarge $I=[-m,m]$ until $d_{\Z\setminus I}(x,y)\le\eta$. Choose a finite interval $H$ containing $J$. Write $x_0=x$, $x_1=y$. For $t\in\Z$ and $i\in\{0,1\}$ we claim
\begin{equation}\label{eq:recover}
 d_{H-t}(z,T^t x_i)\le\eta
 \quad\Longrightarrow\quad P_{I-t}(z,T^t x)=T^t x_i .
\end{equation}
The collar discrepancy is at most $2\eta<\delta$, so the splice is defined. On $I-t$ it is within $\eps+\eta$ of the orbit of $T^t x_i$ by tracing $z$. Outside $I-t$ the same bound follows by tracing $T^t x$. Expansiveness proves the claim.

\emph{Independent choices and ball masses.}
Suppose $(x,y)\notin\fast_\beta(T,d)$ for some $\beta>0$. There are $a>0$ and $t_0\in\N$ with $d(T^t x,T^t y)\ge at^{-\beta}$ for every $t\ge t_0$. Take an integer $p>\diam H+g$ for the specification gap $g$ at accuracy $\eta$, and let $t_j=t_0+jp$ for $j\ge1$. For each $j$ and $i=0,1$ set
\[
 B_{j,i}=\{z:d_{H-t_j}(z,T^{t_j}x_i)\le\eta\}.
\]
For fixed $j$ these compact sets are disjoint by \eqref{eq:recover}. Every finite choice of one set at each of the first $m$ sites has nonempty intersection by specification. In each of the $2^m$ intersections choose one point and give it mass $2^{-m}$. A weak limit along a subsequence as $m\to\infty$ is a probability $\nu$ giving mass $2^{-r}$ to every intersection specified by the first $r$ choices. Indeed the intersections are closed and disjoint, so each has mass at least $2^{-r}$ and these lower bounds sum to one.

For $z\in B_{j,0}$ and $z'\in B_{j,1}$, \eqref{eq:recover} gives
\[
 d(z,z')\ge \frac{d(T^{t_j}x,T^{t_j}y)}{L_{I-t_j}}
 \ge \frac{a t_j^{-\beta}}{L_{I-t_j}} .
\]
By \eqref{eq:splice-growth} and $t_j=t_0+jp$, for every $\gamma>0$ the last expression is at least $e^{-\gamma j}$ for all large $j$. The finitely many earlier bounds are positive. Hence for all sufficiently large $r$, a ball of radius $e^{-\gamma r}/3$ meets at most one of the two choices at each of the first $r$ sites. Its $\nu$-mass is at most $2^{-r}$. Successive radii have constant ratio, so the mass distribution principle gives $\alpha\ge(\log 2)/\gamma$. Letting $\gamma\downarrow0$ contradicts finite dimension.
\end{proof}

For the metrics in Theorem~\ref{thm:weights}, one can take $P_I(u,v)$ equal to $u$ on $I$ and $v$ elsewhere. Choose the collar wide enough that the tail weights contribute less than $\eps$ and $\delta$ small enough to force agreement on the required boundary symbols. The Lipschitz constants are at most one in the supremum metric and at most two in the sum metric. Specification follows by independently filling disjoint enlarged windows.

\begin{remark}\label{rem:common}
Retain the assumptions of Proposition~\ref{prop:geometric}, including specification. If \eqref{eq:splice-growth} holds with $|t|$ in the denominator as $|t|\to\infty$, the common sequence in Theorem~\ref{thm:weights} also exists. To see this, fix $m\ge1$, set $I=[-m,m]$, and take $\eta$ as in the proof. There are arbitrarily large $n$ for which
\[
 \max_{\pm}\ d(T^{\pm n}x,T^{\pm n}y)<n^{-m}
 \qquad\text{whenever } d_{\Z\setminus I}(x,y)\le\eta .
\]
Otherwise choose a violating pair and a sign for each large $n$. At the sites $t_j=\pm(t_0+jp)$ use the selected signs and the corresponding pairs in \eqref{eq:recover}. The intervals $H-t_j$ remain separated by the requisite gap since $|t_j-t_k|\ge p|j-k|$. The preceding mass estimate applies with $|t_j|^{-m}/L_{I-t_j}$ as the separation bound, again contradicting finite dimension. Choosing one such $n=n_m$ successively larger for each $m$ gives the assertion, since every homoclinic pair eventually meets the tail condition.
\end{remark}

\Needspace{9\baselineskip}
\begin{example}[A single transition]\label{ex:step-product}
Let $U=\{0,1\}^{\Z}$ and let $V$ be the subshift forbidding $10$ in Example~\ref{ex:step}. On $U\times V$ take the maximum of the coordinate supremum metrics with weights $2^{-|j|}$ on $U$ and $(1+|j|)^{-1}$ on $V$. This product shift is of finite type and has strong TMP. As in the proof following Example~\ref{ex:step}, the collar can be chosen to make literal replacement on $I$ admissible, so that $L_I=1$ for every interval. The space has dimension $2$ since $V$ is countable and each slice $U\times\{v\}$ has dimension $2$. Take two points with the same $U$ coordinate whose step sequences differ only at the origin. Their distance at time $n$ is $(1+|n|)^{-1}$. They fail \eqref{eq:fast} for $\beta=1$. The step can occur only once along a sequence in $V$.
\end{example}

\Needspace{12\baselineskip}
\subsection{Topological mixing and specification}

The passage from mixing to specification in this setting uses strong TMP on a long interval with two boundary regions. A simultaneous return of two nearby orbits supplies the second boundary. Letting that boundary tend to infinity gives tracing across a single jump.

\begin{proposition}\label{prop:mixing}
Let $T$ be an expansive homeomorphism of a compact metric space with strong TMP. If $T$ is topologically mixing, then $T$ has specification. In particular, topological mixing can replace specification in Proposition~\ref{prop:geometric} and Remark~\ref{rem:common}, with their respective hypotheses on the splicing maps unchanged.
\end{proposition}

\begin{proof}
Fix an expansivity constant $c>0$ and $0<\varepsilon<c$. Choose $\delta,S$ in Definition~\ref{def:tmp} for accuracy $\varepsilon/2$. Take $R\ge1$ such that $S\subseteq[-R,R]$. By uniform continuity of the finitely many iterates there is $\kappa>0$ such that
\[
 d(u,v)<\kappa\quad\Longrightarrow\quad d_{[-R,R]}(u,v)<\delta .
\]
Fix such a pair $(u,v)$. Choose open neighborhoods $U_j$ of $(u,v)$ in $X^2$ of diameter tending to zero and contained in
$\{(a,b):d_{[-R,R]}(a,b)<\delta\}$.
Since $T$ is mixing, $T\times T$ is mixing as well, as is seen by testing open rectangles. Thus there exist integers $q_j\to\infty$ and pairs $(u_j,v_j)\in U_j$ such that
\[
 (T^{q_j}u_j,T^{q_j}v_j)\in U_j.
\]
For $I_j=[0,q_j-1]$ the collar satisfies
\[
 (I_j+S)\setminus I_j\subseteq[-R,-1]\cup[q_j,q_j+R-1].
\]
The two visits to $U_j$ give $d_{(I_j+S)\setminus I_j}(u_j,v_j)<\delta$.
By \eqref{eq:splice} there is $z_j$ tracing $u_j$ on $I_j$ and $v_j$ off $I_j$ within $\varepsilon/2$. Along a subsequence $z_j\to z$. Passing to the limit at each fixed integer time gives
\[
 \begin{aligned}
 d(T^n z,T^n u)&\le\varepsilon/2 &&(n\ge0),\\
 d(T^n z,T^n v)&\le\varepsilon/2 &&(n<0).
 \end{aligned}
\]
Consider a bi-infinite pseudo-orbit $(w_n)$ with its only possible jump from $-1$ to $0$, of size $d(Tw_{-1},w_0)\le\kappa/2$. Setting $v=Tw_{-1}$ and $u=w_0$ gives $w_n=T^n v$ for $n<0$ and $w_n=T^n u$ for $n\ge0$. The preceding point $z$ shadows it within $\varepsilon/2$. Time translation handles an arbitrary jump time with the same tolerance.

Since $\varepsilon<c$, Achigar's one-jump criterion~\cite[Proposition~4]{Achigar} gives the shadowing property. For a continuous map of a compact metric space with shadowing, topological mixing implies specification by Kulczycki, Kwietniak and Oprocha~\cite[Theorem~3.8, \textup{(3)}--\textup{(4)}]{KKO}. To use the nonnegative-time formulation, translate all the prescribed intervals by the same integer $b$ into nonnegative time and replace each target $u_i$ by $T^{-b}u_i$. If $w$ traces the translated data, then $T^b w$ traces the original data. This gives the form of specification used above.
\end{proof}

The argument up to shadowing only requires arbitrarily large return times for each $U_j$. This holds, for example, if $T\times T$ is nonwandering on $X^2$. Indeed, writing $S_0=T\times T$, if $U\cap S_0^{-m}U$ is nonempty for an open set $U$ and $m>0$, a positive return time $r$ of this intersection gives a return of $U$ at $m+r$. Iteration gives arbitrarily large returns. Mixing enters again when passing from shadowing to specification.

The ball estimate in Proposition~\ref{prop:geometric} uses only two choices on each of the intervals $H-t_j$, with a fixed spacing depending on the pair. Which recurrence conditions guarantee these independent choices even when full specification fails?

\subsection{Dependence on the exponent}
For a fixed metric, $\fast_{\beta'}(T,d)\subseteq\fast_\beta(T,d)$ whenever $0<\beta<\beta'$. Indeed, along a subsequence witnessing membership at $\beta^{\prime}$, the expression in \eqref{eq:fast} at $\beta$ acquires the factor $n^{\beta-\beta^{\prime}}\to0$. Thus $\beta\mapsto\hdd{d_2}\fast_\beta(T,d)$ is nonincreasing. Under the normalization \eqref{eq:real-total}, Theorem~\ref{thm:main} realizes every constant value in $[0,\alpha]$. The third coding in Theorem~\ref{thm:cantor-three} shows why the normalization of the full relation matters. In that example the fast relation has twice the dimension of the space for every exponent.

\Needspace{13\baselineskip}
\appendix
\section{Entropy and the separation-time metric}\label{sec:entropy}

We give the calculation for the metric used in Section~\ref{sec:dim}. It explains the factor two and applies to restrictions even when a minimizing chain could leave the invariant set.

\begin{proposition}\label{prop:entropy}
Let $T$ be expansive, let $\rho$ be given by \eqref{eq:chain}, and let $W$ be a nonempty compact invariant subset of $X$. Then
\[
 \hd(W,\rho)=\bl(W,\rho)=\bh(W,\rho)
 =\frac{2\hh(T|_W)}{\log\lambda}.
\]
\end{proposition}

All orbit windows, distances and measures below are restricted to $W$. The comparison $q/4\le\rho\le q$ remains valid there. For a finite open cover $\mathcal U$, write $\mathcal U^{[a,b]}=\bigvee_{j=a}^bT^{-j}\mathcal U$ and let $N(\mathcal U)$ be the minimum subcover cardinality. We use the open-cover definition of entropy, the variational principle, the pointwise ergodic theorem and the standard properties of finite partition entropy as in~\cite{Walters}.

\subsection*{Upper estimate}
A finite open cover $\mathcal U$ of $d$-mesh less than $c$ computes the full entropy $h=\hh(T|_W)$. Indeed, for any other finite open cover $\mathcal V$, take a Lebesgue number $\eta$ and use \eqref{eq:finite-obs} with a smaller tolerance. Then $\mathcal U^{[-L,L]}$ refines $\mathcal V$ for some $L$. Thus
\[
 N(\mathcal V^{[0,n-1]})\le N(\mathcal U^{[-L,n-1+L]}).
\]
The extra $2L$ terms do not affect the entropy rate. In particular $h$ is finite. The members of $\mathcal U^{[-n,n]}$ have $\rho$-diameter at most $\lambda^{-(n+1)}$, and the logarithm of the least number required is $(2n+1)(h+o(1))$. Successive radii have bounded ratio. This proves $\bh(W,\rho)\le 2h/\log\lambda$. If $h=0$, it proves the proposition.

\subsection*{Information on centered windows}
We record the version of the information theorem used for the reverse inequality. For an ergodic invariant probability $\mu$ and a finite Borel partition $\mathcal P=\{P_1,\ldots,P_m\}$,
\begin{equation}\label{eq:smb}
 -\frac{\log\mu(\mathcal P^{[-n,n]}(x))}{2n+1}\longrightarrow h_\mu(T,\mathcal P)
 \quad\text{for almost every }x.
\end{equation}
Here $\mathcal P^{[-n,n]}(x)$ is the atom containing $x$. To see the centered form, let $\mathcal G_j$ be the past generated by times $-j,\ldots,-1$, with $\mathcal G_0$ trivial. Put
$p_{ij}=\mathbb E_\mu(\ind_{P_i}\mid\mathcal G_j)$ and let $g_j=-\log p_{ij}$ on $P_i$.
The martingale convergence theorem~\cite{Durrett} gives $g_j\to g_\infty$ almost everywhere. The limiting conditional probability is positive almost everywhere on $P_i$ by integration on its zero set.

For $t>0$ and each $i$, let $\tau$ be the first $j$ with $p_{ij}<e^{-t}$. As $\{\tau=j\}\in\mathcal G_j$,
\[
 \mu(P_i\cap\{\tau<\infty\})
 =\sum_j\int_{\{\tau=j\}}p_{ij}\,d\mu\le e^{-t}.
\]
Thus $g^*=\sup_j g_j$ has tail bounded by $me^{-t}$ and is integrable. By dominated convergence and the finite entropy chain rule,
\[
 \int g_\infty\,d\mu
 =\lim_{n\to\infty}\frac1n\sum_{j=0}^{n-1}\int g_j\,d\mu
 =h_\mu(T,\mathcal P).
\]
The chain rule for atom probabilities gives
\[
 -\log\mu(\mathcal P^{[-n,n]}(x))=\sum_{j=-n}^{n}g_{j+n}(T^jx)
 \quad\text{almost everywhere}.
\]
In this sum replace $g_{j+n}$ by $g_\infty$. For $j+n\ge K$ the absolute errors are bounded by $H_K(T^jx)$, where $H_K=\sup_{l\ge K}|g_l-g_\infty|$. Centered ergodic averages converge by applying the pointwise theorem to $T$ and $T^{-1}$. Thus the normalized contribution of these errors has upper limit at most $\int H_K\,d\mu$. For each of the first $K$ terms, $g^*(T^{-n+l}x)/n\to0$ almost surely for fixed $l$, since $\sum_n\mu(g^*>\eps n)<\infty$ and $\mu$ is invariant. Finally $H_K\downarrow0$ and $H_K\le2g^*$. Letting $K\to\infty$ proves \eqref{eq:smb}.

\subsection*{Lower estimate}
Fix $0<h_0<h$. The variational principle and ergodic decomposition give an ergodic probability $\mu$ with $h_\mu(T)>h_0$. Choose a finite Borel partition $\mathcal P$ with $\mu$-null boundaries and $h_\mu(T,\mathcal P)>h_0$. One may take a partition of mesh less than $c$ by disjointifying a finite cover by balls with null boundaries. Such a partition is a two-sided generator by \eqref{eq:finite-obs}, so the finite generator theorem applies.

Write $h_P=h_\mu(T,\mathcal P)$ and $m=\#\mathcal P$. For $0<\theta<1/2$ let
\[
 b_m(\theta)=-\theta\log\theta-(1-\theta)\log(1-\theta)
                       +\theta\log(m-1).
\]
Choose $\theta,\delta>0$ small enough that $\gamma=h_P-\delta-b_m(\theta)>h_0$. For some $\eta>0$ the strip
\[
 V=\bigcup_{i=1}^m\{x\in P_i:\dist_d(x,W\setminus P_i)\le\eta\}
\]
has measure less than $\theta$. This follows by shrinking $\eta$ to zero and using the null boundaries. By \eqref{eq:smb} and the ergodic theorem there are $N$ and a set $E$ of positive measure such that for every $x\in E$ and $n\ge N$,
\begin{align*}
 \mu(\mathcal P^{[-n,n]}(x))&\le e^{-(2n+1)(h_P-\delta)},\\
 \#\{j\in[-n,n]:T^jx\in V\}&\le(2n+1)\theta .
\end{align*}
Indeed, the sets where both estimates hold for every $n\ge N$ increase to a set of full measure.

Put $\nu=\mu|_E/\mu(E)$ and $r_n=\lambda^{-(n+L(\eta)+2)}/4$.
If $x\in E$ and $\rho(x,y)\le r_n$, the lower bound in \eqref{eq:chain} gives $s(x,y)\ge n+L(\eta)+2$. By \eqref{eq:finite-obs} we have $d(T^jx,T^jy)<\eta$ for $|j|\le n$. The names can differ only at visits of $x$ to $V$. With $l=2n+1$, the number of possible names is at most
\[
 \sum_{i\le l\theta}\binom li(m-1)^i\le \exp(l b_m(\theta)).
\]
For the inequality, multiply the $i$th term by $z^i$ with $z=\theta/((1-\theta)(m-1))<1$, sum by the binomial theorem and divide by $z^{l\theta}$. Each atom meeting $E$ satisfies the first mass bound above. Consequently
\[
 \nu(B_\rho(x,r_n))\le\mu(E)^{-1}e^{-(2n+1)\gamma}.
\]
Interpolation between successive radii bounds $\nu(B_\rho(x,r))$ by a constant times $r^{2\gamma/\log\lambda}$. The mass distribution principle gives $\hd(W,\rho)\ge2h_0/\log\lambda$. Let $h_0\uparrow h$ and use $\hd\le\bl\le\bh$ to complete the proof of Proposition~\ref{prop:entropy}.
\hfill$\square$

\section*{Use of generative AI}
ChatGPT (OpenAI) assisted with the literature search, the revision of the text and the development of the proof of Proposition~\ref{prop:mixing}.

\Needspace{11\baselineskip}


\begin{thebibliography}{99}
\small\raggedright
\setlength{\itemsep}{3pt}
\interlinepenalty=10000
\bibitem{Achigar} M.~Achigar, A note on Anosov homeomorphisms, \emph{Axioms} \textbf{8} (2019), no.~2, 54. \href{https://doi.org/10.3390/axioms8020054}{doi:10.3390/axioms8020054}.
\bibitem{Artigue} A.~Artigue, Self-similar hyperbolicity, \emph{Ergodic Theory Dynam. Systems} \textbf{38} (2018), 2422--2446. \href{https://doi.org/10.1017/etds.2016.139}{doi:10.1017/etds.2016.139}.
\bibitem{AFG} A.~Artigue, L.~Ferrari and J.~Groisman, Nonstandard analysis of asymptotic points and exponential decay of expansivity constants, \emph{Fund. Math.} \textbf{271} (2025), 237--254. \href{https://doi.org/10.4064/fm241014-2-7}{doi:10.4064/fm241014-2-7}. See also \href{https://arxiv.org/abs/2412.10201v1}{arXiv:2412.10201v1}, Theorem~5.1.
\bibitem{BGL} S.~Barbieri, F.~Garc\'ia-Ramos and H.~Li, Markovian properties of continuous group actions: algebraic actions, entropy and the homoclinic group, \emph{Adv. Math.} \textbf{397} (2022), 108196. \href{https://doi.org/10.1016/j.aim.2022.108196}{doi:10.1016/j.aim.2022.108196}.
\bibitem{BHR} F.~Blanchard, B.~Host and S.~Ruette, Asymptotic pairs in positive-entropy systems, \emph{Ergodic Theory Dynam. Systems} \textbf{22} (2002), 671--686. \href{https://doi.org/10.1017/S0143385702000342}{doi:10.1017/S0143385702000342}.
\bibitem{Bos} M.~D.~Boshernitzan, Quantitative recurrence results, \emph{Invent. Math.} \textbf{113} (1993), 617--631. \href{https://doi.org/10.1007/BF01244320}{doi:10.1007/BF01244320}.
\bibitem{BC} M.~Boshernitzan and J.~Chaika, Diophantine properties of IETs and general systems: quantitative proximality and connectivity, \emph{Invent. Math.} \textbf{192} (2013), 375--412. \href{https://doi.org/10.1007/s00222-012-0413-4}{doi:10.1007/s00222-012-0413-4}.
\bibitem{CHMMP} N.~Chandgotia, G.~Han, B.~Marcus, T.~Meyerovitch and R.~Pavlov, One-dimensional Markov random fields, Markov chains and topological Markov fields, \emph{Proc. Amer. Math. Soc.} \textbf{142} (2014), 227--242. \href{https://doi.org/10.1090/S0002-9939-2013-11741-7}{doi:10.1090/S0002-9939-2013-11741-7}.
\bibitem{CKX} E.~Chen, T.~K\"upper and Y.~Xie, Dimensions and entropies for an expansive homeomorphism, preprint (2025), \href{https://arxiv.org/abs/2502.18162v2}{arXiv:2502.18162v2}.
\bibitem{Durrett} R.~Durrett, \emph{Probability: Theory and Examples}, 5th ed., Cambridge Series in Statistical and Probabilistic Mathematics, vol.~49, Cambridge University Press, Cambridge, 2019.
\bibitem{FHYZ} C.~Fang, W.~Huang, Y.~Yi and P.~Zhang, Dimensions of stable sets and scrambled sets in positive finite entropy systems, \emph{Ergodic Theory Dynam. Systems} \textbf{32} (2012), 599--628. \href{https://doi.org/10.1017/S0143385710000982}{doi:10.1017/S0143385710000982}.
\bibitem{Fathi} A.~Fathi, Expansiveness, hyperbolicity and Hausdorff dimension, \emph{Comm. Math. Phys.} \textbf{126} (1989), 249--262. \href{https://doi.org/10.1007/BF02125125}{doi:10.1007/BF02125125}.
\bibitem{Frink} A.~H.~Frink, Distance functions and the metrization problem, \emph{Bull. Amer. Math. Soc.} \textbf{43} (1937), 133--142. \href{https://doi.org/10.1090/S0002-9904-1937-06509-8}{doi:10.1090/S0002-9904-1937-06509-8}.
\bibitem{Ger} D.~M.~Gerontogiannis, Ahlfors regularity and fractal dimension of Smale spaces, \emph{Ergodic Theory Dynam. Systems} \textbf{42} (2022), 2281--2332. \href{https://doi.org/10.1017/etds.2021.27}{doi:10.1017/etds.2021.27}.
\bibitem{How} J.~D.~Howroyd, On dimension and on the existence of sets of finite positive Hausdorff measure, \emph{Proc. London Math. Soc.} (3) \textbf{70} (1995), 581--604. \href{https://doi.org/10.1112/plms/s3-70.3.581}{doi:10.1112/plms/s3-70.3.581}.
\bibitem{HW} W.~Hurewicz and H.~Wallman, \emph{Dimension Theory}, Princeton Mathematical Series, vol.~4, Princeton University Press, Princeton, NJ, 1941.
\bibitem{KKO} M.~Kulczycki, D.~Kwietniak and P.~Oprocha, On almost specification and average shadowing properties, \emph{Fund. Math.} \textbf{224} (2014), 241--278. \href{https://doi.org/10.4064/fm224-3-4}{doi:10.4064/fm224-3-4}.
\bibitem{LT} E.~Lindenstrauss and M.~Tsukamoto, Double variational principle for mean dimension, \emph{Geom. Funct. Anal.} \textbf{29} (2019), 1048--1109. \href{https://doi.org/10.1007/s00039-019-00501-8}{doi:10.1007/s00039-019-00501-8}.
\bibitem{MH} S.~Meng and X.~Huang, Expansive actions with off-diagonal homoclinic pairs on uniform spaces, \emph{Bull. Sci. Math.} \textbf{212} (2026), 103852. \href{https://doi.org/10.1016/j.bulsci.2026.103852}{doi:10.1016/j.bulsci.2026.103852}.
\bibitem{Mey} T.~Meyerovitch, Pseudo-orbit tracing and algebraic actions of countable amenable groups, \emph{Ergodic Theory Dynam. Systems} \textbf{39} (2019), 2570--2591. \href{https://doi.org/10.1017/etds.2017.126}{doi:10.1017/etds.2017.126}.
\bibitem{Morales} C.~A.~Morales, Measure-expansive systems, preprint (2025), \href{https://arxiv.org/abs/2503.16757}{arXiv:2503.16757}.
\bibitem{Walters} P.~Walters, \emph{An Introduction to Ergodic Theory}, Graduate Texts in Mathematics, vol.~79, Springer-Verlag, New York, 1982.
\bibitem{Williams} R.~Williams, Some theorems on expansive homeomorphisms, \emph{Amer. Math. Monthly} \textbf{73} (1966), 854--856. \href{https://doi.org/10.2307/2314180}{doi:10.2307/2314180}.
\bibitem{YCL} D.~Yuan, E.~Chen and Z.~Lin, Hausdorff measure of sets of distributional chaotic pairs for shift maps, preprint (2019), \href{https://arxiv.org/abs/1911.09897}{arXiv:1911.09897}.
\end{thebibliography}
\end{document}